\documentclass[12pt]{amsart}

\usepackage[colorlinks=true,citecolor=black,urlcolor=black]{hyperref}
\usepackage{tikz-cd}
\usepackage{amscd}
\usepackage{amsmath}
\usepackage{amssymb}
\usepackage{amsfonts}
\usepackage{amsmath}
\usepackage{amscd}
\usepackage{amsthm}
\usepackage[all,cmtip]{xy}
\usepackage[all]{xy} 
\usepackage{bm}
\usepackage[all]{xy}
\usepackage{color}
\usepackage{fullpage}
\newtheorem{theorem}{Theorem}[section]
\newtheorem{lemma}[theorem]{Lemma}
\newtheorem{prop}[theorem]{Proposition}
\newtheorem{coro}[theorem]{Corollary}

\theoremstyle{remark}
\newtheorem{remark}[theorem]{Remark}

\theoremstyle{definition}
\newtheorem{algorithm}[theorem]{Algorithm}

\newcommand{\Gal}{\mathrm{Gal}}

\renewcommand{\frm}{\mathfrak{m}}

\newcommand{\QQ}{\mathbb{Q}}

\newcommand{\IC}{\mathbb{C}}
\newcommand{\IZ}{\mathbb{Z}}
\newcommand{\IR}{\mathbb{R}}
\newcommand{\RR}{\mathbb{R}}

\newcommand{\ZZ}{\mathbb{Z}}
\newcommand{\CC}{\mathbb{C}}

\newcommand{\Qu}{\mathbb{Q}}

\newcommand{\Ce}{{\mathbb{C}}}
\newcommand{\Qp}{{\mathbb{Q}_p}}

\newcommand{\Ze}{\mathbb{Z}}

\newcommand{\Zp}{\mathbb{Z}_p}
\newcommand{\sseq}{\subseteq}

\newcommand{\frP}{\mathfrak{P}}
\newcommand{\lra}{\longrightarrow}
\newcommand{\ra}{\rightarrow}

\newcommand{\ind}{\mathrm{ind}}

\newcommand{\ZG}{{\Ze[G]}}
\newcommand{\ZGv}{{\Ze[G_v]}}
\newcommand{\ZGamma}{{\Ze[\Gamma]}}
\newcommand{\ZGammaw}{{\Ze[\Gamma_w]}}

\newcommand{\Cl}{\mathrm{Cl}}

\newcommand{\calL}{\mathcal{L}}

\newcommand{\calO}{\mathcal{O}}

\newcommand{\tensor}{\otimes}

\newcommand{\id}{\mathrm{id}}

\newcommand{\cl}{\mathrm{cl}}

\newcommand{\CLS}{C_{L,S}}

\newcommand{\CLSf}{C_{L,S}^f}
\newcommand{\CLTf}{C_{L,T}^f}

\newcommand{\CNTf}{C_{N,T}^f}
\newcommand{\ILS}{I_{L,S}}
\newcommand{\ILSf}{I_{L,S}^f}

\newcommand{\INT}{I_{N,T}}
\newcommand{\ILTf}{I_{L,T}^f}
\newcommand{\INTf}{I_{N,T}^f}

\newcommand{\ULS}{U_{L,S}}
\newcommand{\ULT}{U_{L,T}}
\newcommand{\UNT}{U_{N,T}}
\newcommand{\ord}{\mathrm{ord}}

\newcommand{\rk}{\mathrm{rk}}

\newcommand{\inv}{\mathrm{inv}}
\renewcommand{\inf}{\mathrm{inf}}

\DeclareMathOperator{\coho}{H}
\DeclareMathOperator{\cohoZ}{Z}
\DeclareMathOperator{\cohoB}{B}
\DeclareMathOperator{\cohoC}{C}
\DeclareMathOperator{\tcoho}{\smash{\hat{\mathrm{H}}}}
\DeclareMathOperator{\image}{im}

\def\tor{\mathrm{tor}}

\keywords{Global fundamental classes, local fundamental classes,
  computational class field theory, Galois cohomology,
  Shafarevich--Weil theorem}


\date{\today}

\begin{document}

\title[Global fundamental classes]{Computation of global fundamental classes}

\author{Werner Bley}
\address{Department of Mathematics, Ludwig-Maximilians-Universit\"at M\"unchen}
\email{bley@math.lmu.de}

\author{Claus Fieker}
\address{RPTU Kaiserslautern--Landau, Fachbereich Mathematik, Kaiserslautern, Germany}
\email{claus.fieker@rptu.de}

\author{Tommy Hofmann}
\address{Universit\"at Siegen, Naturwissenschaftlich-Technische Fakult\"at, Siegen, Germany}
\email{tommy.hofmann@uni-siegen.de}

\maketitle

\begin{abstract}
We present improved algorithms for computing the global fundamental class of a finite Galois extension of number fields.
By combining local fundamental classes, we reduce the degree of the auxiliary extensions needed in the computation and give a heuristic method for constructing them.
We apply these algorithms through the Shafarevich--Weil theorem to determine Galois groups in towers of number fields and their classes as group extensions.
The algorithms are implemented in OSCAR without restrictions on the Galois group or signature, and we illustrate their performance with explicit examples.
\end{abstract}

\section{Introduction}\label{intro}

Let $L/K$ be a finite Galois extension of number fields of degree $n$, with Galois group $G$, and write $C_L = I_L/L^\times$ for its id\`{e}le class group.
Global class field theory gives a canonical isomorphism
$\smash{\inv_{L/K} \colon \coho^2(G,C_L) \to \tfrac{1}{n}\Ze/\Ze}$,
the invariant map.
The global fundamental class $\alpha_{L/K}$ is the unique class with invariant $\smash{\tfrac{1}{n}+\Ze}$
and is a key ingredient in the cohomological description of class field theory.
Algorithms for computing this class were developed by Debeerst~\cite{DebPhd} and Aslam~\cite{AslamPhd}, building on work of Chinburg~\cite{Chi85}.
In this paper we significantly improve these algorithms, with particular emphasis on the global computations.
As an application, we give an algorithm based on the
Shafarevich--Weil theorem for determining the Galois group over $K$
of the normal closure of an abelian extension $E/L$, together with
its class as a group extension of $G$.

To describe our improvements, we briefly recall the basic ideas of Debeerst's algorithm.
The computation of a global fundamental class involves two tasks:
(a) obtaining a constructive description of
    $\smash{\coho^2(G,C_L)}$, with explicit $2$-cocycles representing its elements, and
  (b) identifying the canonical generator $\alpha_{L/K}$ using an auxiliary Galois extension $N/K$ containing $L$.

For task~(a), Debeerst makes Chinburg's existence proof~\cite{Chi85}
constructive, obtaining a finitely generated $\ZG$-module
$\smash{\CLSf}$ as a subquotient of $C_L$, with canonical isomorphisms
\begin{equation}\label{finite approx iso}
\tcoho^i(G, C_L) \simeq \tcoho^i(G, \CLSf)
\end{equation}
for all $i \in \ZZ$.
Here $S$ denotes a finite $G$-invariant set of places of $L$ which is large enough in the sense of Subsection~\ref{Choosing S}. In
particular, it contains all ramified and all archimedean places of $L$.
Note that neither $S$ nor the $\ZZ[G]$-module $\smash{\CLSf}$ is canonical.

To solve~(b), that is, to single out the global fundamental class $\alpha_{L/K}$ in $\smash{\coho^2(G, C_L)}$,
the idea of Debeerst is to compute a cyclic extension $L'/K$ of degree $n$
with a chosen place of full decomposition group and then to consider the compositum $N = LL'$.
Setting $\Gamma = \Gal(N/K)$ and $G' = \Gal(L'/K)$, the inflation maps
\begin{align*}
  \mathrm{inf}_G^\Gamma \colon \coho^2(G, C_L) \lra \coho^2(\Gamma, C_N),\quad 
  \mathrm{inf}_{G'}^\Gamma \colon \coho^2(G', C_{L'}) \lra \coho^2(\Gamma, C_N)
\end{align*}
are injective and we have
\begin{equation}\label{naive gfc eq}
  \inf_G^\Gamma(\alpha_{L/K}) = \inf_{G'}^\Gamma(\alpha_{L'/K}).
\end{equation}

The local fundamental class at the chosen place of full decomposition group determines $\alpha_{L'/K}$, and in addition,
the inflation maps can be computed by \cite{Holt2006} or \cite{DiHu20}. Thus one can use \eqref{naive gfc eq} to compute
$\alpha_{L/K}$. However, this forces one to work in the composite extension $N/K$ which, in general, has too large a degree for
explicit computations.

As already observed by Chinburg~\cite{Chi85},
if there is a place of full decomposition group in $L/K$, then
we can even use $N = L$. This was implicitly used by Janssen in~\cite{JanPhD}
and is also exploited for the computation of $\alpha_{L'/K}$. 
In this case one relies on the ability to explicitly compute local fundamental classes.
Debeerst~\cite{DebPhd} developed and implemented an algorithm for this local problem
(see also~\cite{BleyBreu2008,BD2013}), which was subsequently improved by Aslam~\cite{AslamPhd}.

We now describe our improvements and modifications of the fundamental class algorithm.
For task~(a) we similarly follow Chinburg's explicit construction of $\smash{\CLSf}$. For the explicit cohomology computation using Holt's algorithm,
we employ a preconditioning step, termed ``shrinking'', introduced in Subsection~\ref{subsec:shrinking}.
Although this step is heuristic, practical experiments show that it greatly improves performance (see Section~\ref{sec:example}).

Before commenting on the improvements in task~(b),
we want to emphasize the unpleasant fact that
$\smash{\CLSf}$ is non-canonical.
The module $\smash{\CLSf}$ depends on auxiliary choices, and making
inflation and reciprocity compatible with these choices requires
additional constructions. We describe these below. For simplicity,
the introduction formulates the relevant identities in terms of
$C_L$. The algorithm and the implementation use finitely generated approximations.

The main improvement in task~(b) concerns the choice of the auxiliary field $N/K$.
We combine Janssen's and Debeerst's approaches and present an algorithm for the computation of the global fundamental class
under an assumption that we describe next. For $v \in S$ we write
$r_v = \left| G/G_v \right|$ where $G_v$
denotes the decomposition group at $v$. We then set
\begin{equation}\label{gcd definition}
  d := \gcd(r_v \colon v \in S).
\end{equation}
Combining the local fundamental classes allows us to compute
$\smash{\alpha_{L/K}^d}$. In particular, if $d=1$, this determines the
global fundamental class without an auxiliary extension.
Note that we always have $d=1$ if there is a place in $S$ with full decomposition group.
By Chebotarev's Density Theorem we can always choose $S$ such that $d=1$ whenever there exist cyclic subgroups
$H_1, \ldots, H_s$ of $G$ such that
\begin{equation}\label{gcd 2}
  \gcd(\left| G/H_i \right| \colon i=1, \ldots, s) = 1.
\end{equation}
Even if \eqref{gcd 2} is not satisfied, we may have $d=1$ depending on the orders of the decomposition groups
$G_v$ at finite ramified places $v$. However, requiring $d=1$ imposes a strong restriction on the structure of the Galois group $G$ and the
ramification in $L/K$. For example, if $G$ is a $p$-group, then we can achieve $d=1$ if and only if there exists a place
with full decomposition group.

{For $d>1$, we have to work in an auxiliary Galois extension $N/K$ containing $L$.
Write $m=[N:L]$ and $\Gamma=\Gal(N/K)$, and let $S_N$ be the set of places of $N$ above $S$.
If $S_N$ satisfies conditions (S1)--(S4) of Subsection \ref{Choosing S} and
\[
  d_N := \gcd([\Gamma:\Gamma_w]\colon w\in S_N)\mid m,
\]
our methods compute $\smash{\alpha_{N/K}^{m}}$.
Since inflation is injective and $\smash{\inf_G^\Gamma(\alpha_{L/K})=\alpha_{N/K}^{m}}$,
the computed power uniquely determines $\alpha_{L/K}$.

The divisibility $d\mid d_N$ makes $m=d$ the optimal target for our heuristic construction,
although such an auxiliary field need not exist (Remark~\ref{rem:no-optimal-auxiliary-field}).
We sampled $202\,952$ Galois extensions $L/\QQ$ of degrees $2$ through $16$
from the LMFDB~\cite{lmfdb}, choosing $S$ to minimize $d$ for each field.
At relative degree $m=d$, we found an extension with $d_N=d$ for $30\,918$ of the
$31\,093$ fields with $d>1$ ($99.44\%$, see Remark~\ref{rem:Nisbetter}).
Allowing $m$ to vary, Proposition~\ref{prop:cyclic-auxiliary-comparison} shows that our approach can always use
the compositum from Debeerst's classical cyclic construction.
Our approach is therefore at least as good in terms of the degree of the auxiliary field,
and Remark~\ref{rem:smaller-auxiliary-field} gives an example where this degree is strictly smaller.
}

As an application of our computation of the global fundamental class we describe an algorithm to make the theorem of Shafarevich--Weil constructive.
As before, let $L/K$ be a finite Galois extension of number fields with group $G$ and let $E/L$ be a finite abelian extension given by
class field theoretic data in $L$. We write $\smash{\tilde E}$ for the normal closure of $E/K$ and set $\smash{\tilde A = \Gal(\tilde E/L)}$. Our
aim is now to determine the extension class of
\[
1 \lra \tilde A \lra \Gal(\tilde E/K) \lra G \lra 1
\]
in $\smash{\coho^2(G, \tilde A)}$.
Theoretically, the theorem of Shafarevich--Weil predicts that the extension class can be determined using the Artin map of $\smash{\tilde E/L}$ and the fundamental class $\alpha_{L/K}$.
We show that for a suitable choice of $\smash{\CLSf}$, this is compatible with the finite approximation in~\eqref{finite approx iso}; see Algorithm~\ref{algo sha}.

For certain applications one is only interested in the isomorphism class of $\smash{\Gal(\tilde E/K)}$. Whereas the computation
of the extension class requires the explicit knowledge of $\alpha_{L/K}$,
we will see that for the weaker isomorphism problem it suffices to compute an arbitrary generator of $\smash{\coho^2(G, C_L)}$.
In particular, we then can completely avoid any computations in field extensions $N/L$; see Corollary~\ref{coro:shafaweak} and Remark~\ref{rem:weak-shafa-algo}.

In this context we mention work of 
Greve \cite{GrevePhd} and Greve--Pauli \cite{GrPa12} who considered the analogous problem in the local case, and the work of Aslam \cite{AslamPhd}
who looked at the global extension class problem as described above.

\subsection*{Implementation}
We now take $K = \QQ$.
Algorithms for computing global fundamental classes of extensions $L/\QQ$ have previously been implemented by Debeerst, Janssen and the first-named author in Magma~\cite{Magma}.
These implementations were restricted to totally real fields and practical for degrees $[L : \QQ] \leq 6$.

The methods of the present paper have been implemented by the authors in OSCAR~\cite{OSCAR,OSCAR-Book,MR3703682},
without restrictions on the Galois group or signature.
For example, we compute the global fundamental class of a totally complex
$A_4$-extension with this property in a few minutes
(see Section~\ref{sec:example}).
In the same section, we also illustrate the aforementioned application to the theorem of Shafarevich--Weil.
For a cyclic extension $E/L$ of degree $424$ over a biquadratic
field $L/\QQ$, we determine $\Gal(E/\QQ)$, a group of order $1696$,
in under a minute.

\subsection*{Organization}
Section~\ref{sec:groupcoho} reviews algorithms for cohomology groups and induced maps, and introduces the shrinking method.
Section~\ref{sec:local} treats the local computations, including local fundamental classes at finite and infinite places.
In Section~\ref{sec:fingen}, we construct finitely generated approximations of id\`{e}le class groups and describe how to compute inflation maps between them.
Section~\ref{computation of gfc} presents our algorithm for the global fundamental class, the heuristic construction of auxiliary extensions, and the reduction to Galois $p$-extensions.
Section~\ref{sec:shafa} develops the application to Galois group computations via the Shafarevich--Weil theorem, including the variant that determines only the isomorphism class of the group.
Section~\ref{sec:example} illustrates these algorithms with explicit computations.
Appendix~\ref{f-induction} gives the explicit construction of a map inducing inflation on the finitely generated approximations.

\subsection*{Funding}
The authors gratefully acknowledge support from the Deutsche Forschungsgemeinschaft – Project-ID 286237555 – TRR 195 (Fieker \& Hofmann); and Project-ID 539387714 (Hofmann).

\subsection*{Notations and conventions}
For a number field $F$, we write $\calO_F$ for its ring of integers and $\cl(F)$ for its ideal class group.
For a finite set $S$ of places of $F$, we denote the ring of $S$-integers by $\calO_{F,S}$, its unit group by $\smash{U_{F,S} = \calO_{F,S}^\times}$,
and its $S$-ideal class group by $\cl_S(F)$.
Thus $\cl_S(F)$ is the quotient of $\cl(F)$ by the subgroup generated by the classes of the prime ideals corresponding to the finite places in $S$.
In a tower $N/L/K$ of number fields, we use $u$, $v$, and $w$ for places of $K$, $L$, and $N$, respectively.
We write $u = v|_K$ to mean that $v$ lies above $u$.
The corresponding completion is denoted by $K_u$.

\section{Algorithms for group cohomology}\label{sec:groupcoho}

Our algorithms for Galois cohomology rely on the ability to compute the second cohomology groups in the classical setting of finite groups acting on finitely generated abelian groups.
In Subsection \ref{subsec:coho} we review the necessary theoretical and algorithmic background from the literature.
Sections~\ref{subsec:induced} and~\ref{subsec:shrinking} describe improvements to the computation of cohomology groups, which are important for later applications.

\subsection{Cohomology groups}\label{subsec:coho}

Let $G$ be a finite group and $A$ a $\ZZ[G]$-module.
For $n \geq 1$ we denote by $\coho^n(G, A)$ the $n$th cohomology group of $G$ with coefficients in $A$.

We define the cohomology groups using the standard cochain complex. More precisely, for $n \ge 1$
we denote by $\cohoC^n(G, A)$ the $n$-cochains, that is,
the set of functions $G^n \to A$, and by $d^{n+1} \colon \cohoC^{n}(G, A) \to \cohoC^{n+1}(G, A)$
the coboundary homomorphisms. In addition, we set $C^0(G, A) := A$.
Then
\[ \coho^n(G, A) = \cohoZ^n(G, A)/{\cohoB^n(G, A)}\]
where $\cohoZ^n(G, A) = \ker(d^{n + 1})$ are the $n$-cocycles and $\cohoB^n(G, A) = \image(d^n)$ the $n$-coboundaries.
Elements of $\coho^n(G, A)$ will be represented by classes $[\gamma]$ of $n$-cocycles $\gamma \in \cohoZ^n(G, A)$.

{
Later, we will use classical results in Galois cohomology formulated in terms of the Tate cohomology groups $\tcoho^n(G,A)$. For the explicit computations below, we only require degrees $n \geq 0$. Recall that
$\tcoho^n(G,A)=\coho^n(G,A)$ for $n\geq 1$,
whereas
$
\tcoho^0(G,A)=A^G/N_G(A).
$
Here, $A^G$ denotes the submodule of $G$-invariant elements and $N_G(a)=\sum_{g\in G}ga$ is the norm of $a \in A$.
}

If $A$ is a finitely generated $G$-module, the cohomology groups $\coho^n(G, A)$ are finite abelian groups. 
Although these groups are in principle computable using the standard cochain complex,
there exist much more efficient specialized algorithms for low-dimensional cohomology groups.
In our applications, we will make repeated use of an algorithm of Holt~\cite[2.2]{Holt2006} for computing the second cohomology group $\coho^2(G, A)$.

\begin{remark}\label{rem:holt}
We will comment on what it means to compute a cohomology group as well as the complexity-theoretic limitations.
\begin{enumerate}
    \item 
      Holt's algorithm determines an abstract finitely generated abelian group $M$ together with a map 
$\mu_A \colon M \to \cohoZ^2(G, A)$ such that the composition 
\[\begin{tikzcd}
	M & {\cohoZ^2(G, A)} & {\coho^2(G, A)}
	\arrow["{\mu_A}", from=1-1, to=1-2]
	\arrow[from=1-2, to=1-3]
\end{tikzcd}\]
is an isomorphism, and such that images and preimages of elements under $\mu_A$ can be computed.
In particular, one obtains generators of $\coho^2(G, A)$, represented by $2$-cocycles,
and an algorithm to express arbitrary $2$-cocycles in terms of the generators.
      We will refer to this datum as a \textit{realization} of $\coho^2(G, A)$, and 
      by \textit{computing $\coho^2(G, A)$} we will mean computing a realization for $\coho^2(G, A)$. We finally emphasize
      that the map $\mu_A$ is not required to be a homomorphism.

    \item
      We also comment on the complexity of Holt's algorithm, since it is a limiting factor in our applications and motivates various improvements.
      For a fixed group $G$, the complexity of Holt's algorithm depends mainly on the number of generators of the abelian group $A$.
      Hence, given a choice, we try to construct $G$-modules with as few generators as possible.
\end{enumerate}
\end{remark}

\subsection{Explicit computations with induced maps}\label{subsec:induced}

Let $G$ be a finite group, let $n \geq 1$ and let $f \colon A \to B$ be a morphism of $G$-modules. The induced map $f^* \colon \coho^n(G, A) \to \coho^n(G, B)$ is given by post-composition with $f$, and hence, given a cohomology class $[\gamma]$ with $\gamma \in \cohoZ^n(G, A)$, the image $f^\ast([\gamma]) = [f \circ \gamma]$ can easily be computed.

We now consider the problem of determining preimages under induced maps in the following situation.
Let
\[\begin{tikzcd}
	0 & A & B & C & 0
	\arrow[from=1-1, to=1-2]
	\arrow["f", from=1-2, to=1-3]
	\arrow["g", from=1-3, to=1-4]
	\arrow[from=1-4, to=1-5]
\end{tikzcd}\]
be an exact sequence of $G$-modules.
Assume that for a fixed $n \ge 1$, the induced map $g^* \colon \coho^n(G, B) \to \coho^n(G, C)$
is an isomorphism (which happens, for example, if $A$ is cohomologically trivial).
Properties of the connecting homomorphisms in the long exact sequence
show that given a cohomology class in $\coho^n(G, C)$ with representative $\gamma \in \cohoZ^n(G, C)$,
the preimage under $g^*$ can be found as follows:
\begin{enumerate}
    \item 
    Determine $\beta' \in \cohoC^n(G, B)$ such that $g^*(\beta') = \gamma$.
    \item
    Determine $\alpha \in \cohoC^{n + 1}(G, A)$ such that $f^*(\alpha) = d^{n+1}(\beta')$.
    Note that $\alpha \in \cohoZ^{n+1}(G, A)$ and if $\delta \colon \coho^n(G, C) \lra \coho^{n+1}(G, A)$
    denotes the connecting homomorphism, then $\delta([\gamma]) = [\alpha]$. Since $\delta = 0$
    we deduce $\alpha \in \cohoB^{n+1}(G, A)$.
    \item
    Find $\alpha' \in \cohoC^n(G, A)$ such that $d^{n+1}(\alpha') = \alpha$.   
    \item
    The element $\beta = \beta' - f^*(\alpha')$ is contained in $\cohoZ^n(G, B)$
    and satisfies $g^*(\beta) = \gamma$.
\end{enumerate}

Note that Steps~(1)--(2) require determining preimages of cochains under $f^*$ and $g^*$, for which it is sufficient to only determine preimages of elements under $f$ and $g$, respectively.

\begin{remark}\label{rem:explicitinduced}
We consider the situation for $n = 2$.
\begin{enumerate}
    \item
    As mentioned before, Steps~(1) and~(2) require only computations with the morphisms $g$ and $f$.
    For Step~(3) the following subtask has to be solved:
    Given a coboundary $\alpha \in \cohoB^3(G, A)$ determine $\alpha' \in \cohoC^2(G, A)$ such that $d^{3}(\alpha') = \alpha$. This can be accomplished using the infrastructure of Holt's algorithm; see~\cite[p. 228]{Holt2006}.
    \item
  Assume that we have computed a realization for $\coho^2(G, C)$, that is, we have determined 
  an abelian group $M$ and a map $\mu_C \colon M \to \cohoZ^2(G, C)$ such that
  \[ M \lra \cohoZ^2(G, C) \lra \coho^2(G, C) \]
  is an isomorphism and such that we can determine images and preimages of elements under $\mu_C$.
  From this we can derive a realization for $\coho^2(G, B)$ as follows:
  The preceding discussion allows us to determine a set-theoretic section $s \colon \cohoZ^2(G, C) \to \cohoZ^2(G, B)$
  of the induced map $g^* \colon \cohoZ^2(G, B) \lra \cohoZ^2(G, C)$.
  Setting $\mu_B = s \circ \mu_C \colon M \to \cohoZ^2(G, B)$, we obtain the following commutative diagram:
\[\begin{tikzcd}
	& {\cohoZ^2(G, B)} & {\coho^2(G, B)} \\
	M & {\cohoZ^2(G, C)} & {\coho^2(G, C)}.
	\arrow[from=1-2, to=1-3]
	\arrow["{\mu_B}", from=2-1, to=1-2]
	\arrow["{\mu_C}", from=2-1, to=2-2]
	\arrow["{g^*}", from=1-2, to=2-2]
	\arrow[from=2-2, to=2-3]
	\arrow["{g^*}", from=1-3, to=2-3]
\end{tikzcd}\]
Since we can determine images of $\mu_C$ by assumption and of $s$ by the preceding discussion, the same is true of $\mu_B$.
If $\beta \in \cohoZ^2(G, B)$ and $\mu_C(m) = g \circ \beta$, then $\mu_B(m) = s(g \circ \beta) = \beta$ by construction. So
we also can compute preimages under $\mu_B$.
\end{enumerate}
\end{remark}

\subsection{Shrinking}\label{subsec:shrinking}

Let $G$ be a finite group and $B$ a finitely generated $G$-module, for which we want to determine a realization of
$\coho^2(G, B)$. As $\lvert G \rvert \cdot \coho^2(G, B) = 0$, it is sufficient to consider
$B/\bigoplus_{p \, \nmid \, \lvert G \rvert} B_p$, where $B_p = B[p^{\infty}]$ is the Sylow $p$-subgroup of $B$.
So we assume without loss of generality that $B$ has no $p$-torsion for $p \nmid |G|$.
In view of Remark~\ref{rem:holt}, for computational purposes it is an advantage to apply
Holt's algorithms to $G$-modules $B$, where $\rk_\ZZ(B) + \sum_{p \, \mid \, \lvert G \rvert} \rk_p(B)$ is small.
Here $\rk_p(B) := \dim_{\mathbb{F}_p}(B_p / pB_p)$ is the $p$-rank of $B_p$.
We will use the following method to reduce the original task to the computation with a module $C$, where this quantity is potentially smaller:
\begin{enumerate}
  \item
    Take a random element $b \in B$ and let $A = \langle b \rangle$ be the $G$-submodule of $B$ generated by $b$. Explicitly, we construct the abelian group generated by $\{g\cdot b \mid g \in G\}$
    and test whether this group is $\ZZ$-free of rank $|G|$. If not, we choose a different $b$.
    If this fails for several choices of $b$ (or if the rank of the torsion-free part of $B$ is too small),
    we give up.
\item
    Determine the $G$-module $C = B/A$.
  \item
    Use Holt's algorithm to determine a realization for $\coho^2(G, C)$.
  \item
    Since $A$ is a free $G$-module, it is cohomologically trivial, and we can use Remark~\ref{rem:explicitinduced}~(2) to obtain a realization for $\coho^2(G, B)$. 
  \end{enumerate}

  Actually we iterate (1) and (2) in the following way: after Step (2) take $C = B/A$ and set
  $C' := \oplus_{p \nmid |G|}C_p$. Then go to Step (1) replacing $B$ by $C/C'$.

Note that $B$ contains a free $G$-module as long as the $\QQ[G]$-module $B \otimes_\ZZ \QQ$ has a direct summand isomorphic to the regular module $\QQ[G]$, which can be read off from the complex character of $B \otimes_\ZZ \QQ$ and the character table of $G$.
The $G$-module $C$ in Step~(3) satisfies $\rk_\ZZ(C) = \rk_\ZZ(B) - \lvert G \rvert$, but $C$ will not necessarily have a smaller number of generators than $B$.
On the other hand, since $b$ in Step (1) is usually chosen among the free generators of $B$,
heuristically the difference $\sum_{p \, \mid \, \lvert G \rvert} \rk_p(B/A) - \sum_{p \, \mid \, \lvert G \rvert} \rk_p(B)$
is expected to be small. Note in this context that the $G$-modules $\smash{\CLSf}$ that we will construct in Section \ref{sec:fingen}
often have a large $\Ze$-rank by construction. 

In the rest of the paper, we will make use of this \textit{shrinking} method whenever a second cohomology group is to be computed. 
We refer the reader to the example computations in Section \ref{sec:example}, where the impact of the shrinking method is illustrated.

\section{Local computations}\label{sec:local}

In this section we consider algorithms for Galois cohomology of local fields. This includes the computation of the second cohomology group itself as well as the computation of the local fundamental class,
which then plays an important role in the computation of global fundamental classes.

Throughout this section, we use the following notation. By $L/K$ we denote a normal extension of number fields with Galois group $G = \Gal(L/K)$.
Furthermore, we fix a place $v$ of $L$ and denote by $G_v$ the Galois group of $L_v/K_u$, where $u$ is the place of
$K$ lying below $v$, and set $n_v = [L_v : K_u]$.
We let $\inv_v \colon {\coho^2(G_v, L_v^\times)} \to \frac{1}{n_v}\ZZ/\ZZ$ denote the local invariant map; see, for example, 
\cite[Chapter VII]{Neu08}.

\subsection{General strategy}\label{subsec:localcohom1}

The general strategy for computing a realization of the cohomology group $\coho^2(G_v, L_v^\times)$ requires the following two steps:
\begin{enumerate}
    \item
         Determine a cohomologically trivial $\ZZ[G_v]$-submodule $X_v  \subseteq L_v^\times$, such that $L_v^\times/X_v$ is a finitely generated $\ZZ[G_v]$-module. With this choice of $X_v$ the induced map $\coho^2(G_v, L_v^\times) \to \coho^2(G_v, L_v^\times/X_v)$ is an isomorphism.
     \item
       Apply Holt's algorithm to compute a realization of $\coho^2(G_v, L_v^\times/X_v)$. 
\end{enumerate}

\subsection{Finite places}\label{subsec:finite places}
Here $L_v/K_u$ is a Galois extension of finite field extensions of $\Qp$. For $l \ge 1$ we write $U_{L_v}^l = 1 + \frP_{L_v}^l$
for the principal units of level $l$ and $U_{L_v} = \calO_{L_v}^\times$ for the units.
\subsubsection{Computation of $X_v$ for finite places}\label{X_v finite case}
For Step~(1) we use the following approach, which goes back to \cite[\S{}1, Proposition 3]{Ser67} and was already used for computational
purposes in \cite{Fi09, BD2013, DebPhd, AslamPhd}:
We choose a full projective $\Zp[G_v]$-lattice $\calL \sseq \calO_{L_v}$ upon which the $p$-adic
exponential map is defined and set $X_v = \exp(\calL)$.
While this approach works in any situation, in view of Remark~\ref{rem:holt}~(2) we would like to choose $X_v$ such that $L_v^\times/X_v$ has few generators. Depending on the ramification, we make the following modifications to the choice of $X_v$:

\begin{itemize}
  \item If $L_v/K_u$ is unramified, then $U_{L_v}$ and $U_{L_v}^l$, $l \geq 1$, are cohomologically trivial by~\cite[Th. 2.6]{EN2018}, and we can choose $X_v = U_{L_v}$, resulting in $L_v^\times/X_v \cong \ZZ$.
\item If $L_v/K_u$ is tamely ramified, then by \cite[Th. 2.6]{EN2018} the group of principal units $U_{L_v}^{l}$ is cohomologically trivial for $l \geq 1$. This allows us to choose $X_v = U_{L_v}^1$, resulting in $L_v^\times/X_v \cong \ZZ \times k_v^\times$, where $k_v^\times$ is the multiplicative group of the residue field of $L_v$.

\item If $L_v/K_u$ is weakly ramified, that is, the second ramification group is trivial, then
  by \cite[Th. 2.6]{EN2018} the group $U_{L_v}^{lg + 1}$ is cohomologically trivial for all $l \geq 1$,
  where $g$ is the order of the first ramification group. Hence we can choose $X_v = U_{L_v}^{g + 1}$.
\end{itemize}
Thus, except in the wildly ramified case, we can choose $X_v$ such that the abelian group $L_v^\times/X_v$ has at most two generators.

Note that in all cases we can determine the finitely generated abelian group $L_v^\times/X_v$ by exact global computations:
Let $\mathfrak P$ be the maximal ideal of $\mathcal{O}_{L}$ corresponding to $v$ and $k \geq 1$.
Then $U_{L_v}^1/U_{L_v}^k \simeq (1 + \mathfrak P)/(1 + \mathfrak P^k)$ can be determined using algorithms
from~\cite[Section 4.2]{Coh00}, which shows the claim for the at most weakly ramified case.
In the general case we essentially apply \cite[Lemma 3.5 and Remark 3.6]{Bl2003} to compute $L_v^\times / X_v$ as an abstract
abelian group together with the corresponding $G_v$-module structure. See~\cite[\S{}2.1]{DebPhd} or
\cite[\S 4.2.3]{BleyBreu2008} for further details.

\begin{remark}\label{rem:chooseX}
For applications in the context of Shafarevich's theorem (Section \ref{sec:shafa}) it is necessary that for a given $k \geq 1$ 
the chosen subgroup $X_v$ satisfies $X_v \subseteq U_{L_v}^k$.
The choice of $X_v$ described above can be adjusted to accommodate this additional requirement. This is clear if $L_v/K_u$ is at most weakly ramified. In the general case, we can use $X_v = \exp(\mathfrak{p}^l \mathcal{L})$, with $l$ large enough, where $\mathfrak p$ is the maximal ideal of $\mathcal{O}_{K_u}$.
\end{remark}

\begin{remark}
Assume that $\tilde X_v \subseteq L_v^\times$ is another cohomologically trivial $\ZZ[G_v]$-module such that $L_v^\times/\tilde X_v$ is finitely generated.
Assuming $\tilde X_v \subseteq X_v$, the projection $L_v^\times/\tilde X_v \to L_v^\times/X_v$ induces an isomorphism
\[ \coho^2(G_v, L^\times_v/\tilde X_v) \longrightarrow \coho^2(G_v, L^\times_v/ X_v).\]
If $\coho^2(G_v, L^\times_v/X_v)$ has already been determined,
the results of Subsection~\ref{subsec:induced} can be used to determine images and preimages under this map,
thus avoiding the expensive computation of $\coho^2(G_v, L_v^\times/\tilde X_v)$ using Holt's algorithm.
\end{remark}

\begin{remark}
  The computations described in this section yield a realization of $\coho^2(G_v, L_v^\times/X_v)$. In particular, since this group is cyclic, we can determine an explicit element of $\cohoZ^2(G_v, L_v^\times/X_v)$, whose class is a generator of $\coho^2(G_v, L_v^\times/X_v)$.
\end{remark}

\subsubsection{The local fundamental class for finite places}

We now discuss the computation of the local fundamental class, which by definition is the unique element $\alpha_v \in \coho^2(G_v, L_v^\times)$ with $\inv_v(\alpha_v) = \smash{\tfrac 1{n_v}} + \Ze$.
By computing the fundamental class we mean, after choosing $X_v \subseteq L_v^\times$ as in the previous subsection, the computation of $\alpha_v^f \in \coho^2(G_v, L_v^\times/X_v)$ such that $\alpha_v^f$ is the image of $\alpha_v$ under the induced isomorphism $\coho^2(G_v, L_v^\times) \to \coho^2(G_v, L_v^\times/X_v)$.

We will follow the general strategy of Debeerst~\cite{DebPhd},
which is based on \cite[XIII §5, Ex. 2]{Ser79}; see also~\cite[Algorithm 15]{BD2013}.
After sketching Debeerst's algorithm, we will explain our improvements.

Let $\pi_u$ and $\pi_v$ be uniformizing elements of $K_u$ and $L_v$, respectively. Let $e$ be the ramification index and let $f$ be the inertia degree of $L_v/K_u$, and let $E$ be the maximal unramified subextension of $L_v/K_u$.
Finally, let $N/E$ be unramified of degree $e$. Thus the compositum $F = NL_v$ is an unramified extension of $L_v$ of degree $e$ and $N/K_u$ is unramified of degree $n_v$.
Denote by $\varphi$ the Frobenius automorphism of $N/K_u$.
Choose $k \geq 0$ such that $U_{L_{v}}^k \subseteq X_v$.

\begin{algorithm}[Debeerst]\label{alg:locfund}
With the setup of the preceding paragraph, the following steps determine the local fundamental class:
\begin{enumerate}
    \item
      Determine a solution $\overline{x} \in U_F/U_F^{k + 2}$ of the norm equation 
      \[ N_{F/L_v}(x) \equiv z \bmod U_{L_v}^{k + 2}, \]  where $z = \pi_u \pi_v^{-e} \in U_{L_v}$,
      and set $\pi := x \pi_{L_v}$.
    \item
      For each $\sigma \in G_v$, let $\hat \sigma \in \Gal(F/K_u)$
      be the automorphism which is uniquely determined by $\hat \sigma|_{L_v} = \sigma$
      and $(\hat \sigma|_N) = \varphi^{-j}$ with $0 \leq j \leq f - 1$. 
Then determine $u_\sigma \in U_F$ such that
    \[ u_\sigma^{\varphi^f - 1} \equiv \frac{\hat \sigma(\pi)}\pi \bmod U_F^{k + 2}. \]
    (Here we identify $\varphi^f$ with the Frobenius automorphism of $F/L_v$.)
    \item
    Use \cite[Eqs. (6) \& (7)]{BD2013} and the constructed elements $\hat \sigma$, $\pi$ and $u_\sigma$, where $\sigma \in G_v$, to determine the (inverse of the) fundamental class.
\end{enumerate}
\end{algorithm}

\subsubsection*{Solving the norm equation.}
We now consider Step~(1) of Algorithm~\ref{alg:locfund}: Given $z \in U_{L_v}$ and $l \geq 1$, determine $x \in U_F$ such that $N_{F/L_v}(x) \equiv z \bmod U_{L_v}^l$.
An algorithm for solving such a norm equation was described by Pauli in \cite[Section 6]{Pau06}, which proceeds as follows.
First choose $s \ge 1$ such that $N_{F/L_v}(U_{F}^l) \subseteq U_{L_v}^s$. In our special case,
$F/L_v$ is unramified so that we can take $s=l$ by \cite[Ch.~V, Prop.~1]{Ser79}. Then the norm map $N_{F/L_v}$ induces a
homomorphism $\overline N \colon U_{F}/U_{F}^l \to U_{L_v}/U_{L_v}^s$ between finitely generated abelian groups
for which we can compute finite presentations using techniques from~\cite{Coh00} or \cite{MR1972751}.
This allows us to determine $\overline x$ by computing a preimage of $\overline z$ under $\overline N$.

In practice, a limiting factor of Pauli's algorithm is the computation of generators and
relations of $U_F/U_F^l$ and $U_{L_v}/U_{L_v}^s$, respectively.
Instead, we solve norm equations $N_{F/L_v}(x) = z$ using the following alternative approach,
where the main idea is to reduce the norm equation to a trace equation.

\begin{algorithm}
  With the setup of the preceding paragraph, the following steps determine a solution to the norm equation $N_{F/L_v}(x) = z$:
  \hfill
\begin{enumerate}
\item
    Determine an element $a \in U_{F}$ such that $N_{F/L_v}(a) \equiv z \bmod U_{L_v}^1$,
    which amounts to solving the corresponding norm equation over the residue field extension.
    Replacing $z$ by $N_{F/L_v}(a^{-1})z \in U_{L_v}^1$, we may assume that $z \in U_{L_v}^1$.
  \item Let $e_{\mathrm{abs}}$ be the ramification index of $L_v/\QQ_p$ and let $n$ be an integer satisfying $n > e_{\mathrm{abs}}/(p-1)$. Then the $p$-adic logarithm is defined on $U_{L_v}^n$.
    We pick random elements $y \in U_{F}^1$ until $N_{F/L_{v}}(y) z \in U^n_{L_v}$.
    Then, by replacing $z$ by $N_{F/L_{v}}(y) z$, we may assume that $\log(z)$ is defined.  
  \item
    We now determine $x' \in \mathfrak{P}_F^n$ such that $T_{F/L_v}(x') = \log(z)$,
    which can be done using linear algebra as the trace is linear.
    Then $x:= \exp(x')$ satisfies $N_{F/L_v}(x) = z$.

\end{enumerate}
\end{algorithm}

It is now straightforward to adapt this approach to compute a solution to the norm congruence in Step~(1).

\subsubsection*{Solving the congruence in Step~(2).}
We now consider Step~(2) of Algorithm~\ref{alg:locfund}.
For ease of notation, we denote the Frobenius automorphism of the unramified extension $F/L_v$
of degree $e$ by $\phi$, so that we have to compute approximations to the solutions $u_\sigma$ of the equation $u_\sigma^{\phi - 1} = c$,
where $c = \hat{\sigma}(\pi)/\pi$.  
First note that by construction (see the proof of correctness for \cite[Algorithm 15]{BD2013})
we have $N_{F/L_v}(c) = c \phi(c) \dotsm \phi^{e-1}(c)=  1$.

As $F/L_v$ is unramified, the automorphisms $\id_{F},\phi^1,\dotsc,\phi^{e-1}$ are all distinct when restricted
to the residue field of $F$. Hence the restrictions are linearly independent by Dedekind's independence theorem. 
By drawing random elements, we can find $\gamma \in \mathcal{O}_{F}$ such that
\[
  \mu := \gamma + c\phi(\gamma) + c\phi(c)\phi^2(\gamma) + \dotsb + c\phi(c)\dotsm
  \phi^{e-2}(c)\phi^{e-1}(\gamma)\not\equiv 0 \bmod \mathfrak{P}_{F}.
\]
From $N_{F/L_{v}}(c) = 1$, we obtain $c\phi(\mu) =  \mu$,
and since $\mu$ is invertible by construction, the element $u_\sigma := \mu^{-1}$ is a solution of
$u_\sigma^{\phi - 1} = c$.

\subsection{Infinite places}\label{subsec:localcohom2}\label{Choosing S}
We now consider the situation of an infinite place $v$.
Here $L_v$ and $K_u$ are either $\Ce$ or $\RR$. If $L_v = \Ce$ and $K_u = \RR$, we write $G_v = \langle g \rangle$ with
$g$ denoting complex conjugation.
  Rather than constructing a suitable finitely generated quotient of $L_v^\times$, we follow Chinburg and construct a suitable finitely generated $\ZGv$-submodule $W_v$ of $L_v^\times$ which contains the $S$-unit group $\ULS$ and such that the inclusion induces isomorphisms in $G_v$-cohomology. To this end, we fix a finite set $S$ of places of $L$ satisfying the following conditions:
\begin{itemize}
\item[(S1)] $S$ is $G$-invariant.
\item[(S2)] $S$ contains every finite place that is ramified in $L/K$.
\item[(S3)] $S$ contains all archimedean places of $L$.
\item[(S4)] $\cl_S(F)=0$ for every intermediate field $K\sseq F\sseq L$, where $\cl_S(F)$ denotes the $S$-ideal class group of $F$, that is, the quotient of $\cl(F)$ by the subgroup generated by the classes of the finite places of $F$ lying below places in $S$.
\end{itemize}

While conditions (S1)--(S3) are easily achieved, ensuring (S4) can be time-consuming, as it involves determining the intermediate fields $F$ and computing their $S$-ideal class groups.

We denote the $S$-unit group of $L$ by $U_{L,S}$.

\subsubsection{Approximation via submodules}
For infinite places $v$ we use the following result of Chinburg.

\begin{prop}[{\cite[Lemma 2.1]{Chi85}}]\label{Lemma 2.1}
  Let $v \in S$ be an archimedean place and let $\iota_v \colon L \hookrightarrow L_v$ be a corresponding embedding. Then there
  exists a finitely generated $\ZGv$-submodule $W_v$ of $L_v^\times$ such that
  \begin{itemize}
  \item[(i)] $\iota_v(\ULS) \sseq W_v$ and $W_v / \iota_v(\ULS)$ is torsion-free,
  \item[(ii)] the inclusion $W_v \subseteq L_v^\times$ induces $\hat H^i(G_v, W_v) \simeq \hat H^i(G_v, L_v^\times)$ for all $i \in \Ze$,
  \item[(iii)] if $W_v'$ is another finitely generated $\ZGv$-submodule of $L_v^\times$ such that (i) and (ii) hold, then there is a
    $G_v$-module homomorphism $f \colon W_v \to W_v'$ which induces isomorphisms of the $G_v$-cohomology groups and such that
    $f|_{ \iota_v(\ULS)}$ is the identity.
  \end{itemize}
\end{prop}

For future reference, we recall parts of the proof of \cite[Lemma 2.1]{Chi85}
for which we refer the reader for more details.
We also recall that the algorithmic realization of
the construction of $W_v$ is discussed in \cite[page 72]{DebPhd} and \cite{AslamPhd}.

If $G_v$ is trivial, we simply use $W_v = \iota_v(\ULS)$. Otherwise we
have $K_u = \IR, L_v = \IC$ and $G_v = \{1, g\}$. We let $(\IZ, U_{L,S,\tor})$ denote the unique (up to isomorphism) 
non-trivial extension of $\IZ$ by $U_{L,S,\tor}$, where all modules are considered as $\IZ[G_v]$-modules. We recall that
as abelian groups
\[
  (\IZ, U_{L,S,\tor}) \simeq U_{L,S,\tor} \oplus \IZ \simeq \langle \theta \rangle \oplus \IZ g_1
\]
with $ \langle \theta \rangle = U_{L,S,\tor}$ and $g_1 = (0,1)$. Here $g$ acts naturally on $\theta$ and $gg_1 = (\theta, 1)$.

Then Chinburg constructs an isomorphism
\begin{equation}\label{psi Chinburg}
  \psi \colon  (\IZ, U_{L,S,\tor}) \oplus \IZ^{a-1} \oplus \ZGv^b \lra \ULS.
\end{equation}
We write $g_2, \ldots, g_a$ for the $\IZ$-basis of the $\IZ^{a-1}$-summand of the left hand side and $h_1, \ldots, h_b$ for a $\ZGv$-basis of the
$\ZGv^b$-summand. Since $g_2, \ldots, g_a$ are fixed by $G_v$, we have $\iota_v(\psi(g_i)) \in \IR$ and it is crucial to choose $g_2, \ldots, g_a$
such that $\iota_v(\psi(g_i)) > 0$. We henceforth take \eqref{psi Chinburg} as an identity and usually omit the use of $\iota_v$ in
our notation. Finally, for $i = 2, \ldots, a$ we choose $\lambda_i \in \IC$ with $N_{G_v}(\lambda_i) = \iota_v(g_i)$.
By multiplying each $\lambda_i$ by suitable
elements on the unit circle, we may ensure that $\prod_{i=2}^a \lambda_i^{a_i + b_ig} \in \ULS$ for some integers $a_i$ and $b_i$, if and only if
$a_i = b_i$ for all $i$. We will systematically use additive notation and define
\begin{equation}\label{W_v def}
  W_v :=  (\IZ, U_{L,S,\tor}) \oplus \bigoplus_{i=2}^a \ZGv\lambda_i \oplus \bigoplus_{j=1}^b \ZGv h_j,
\end{equation}
where $ (\IZ, U_{L,S,\tor})$ and the $\ZGv^b$-summand are identified with those of $\ULS$ and $(1+g)\lambda_i = g_i$ for $i = 2, \ldots, a$.

\subsubsection{The local fundamental class for infinite places}
We only have to consider the case  $K_u = \IR$ and  $L_v = \IC$. Here $G_v = \{1, g\}$ and $\coho^2(G_v, L_v^\times)$ is cyclic
of order two. The local fundamental class is represented by the $2$-cocycle $c \in \cohoZ^2(G_v, L_v^\times)$ defined by
\[
  c(h_1, h_2) = \begin{cases} 1, & \text{if } h_1 = 1 \text{ or } h_2 = 1, \\
                              -1,& \text{if } h_1 = g \text{ and } h_2 = g.
               \end{cases}
\]

\section{Finitely generated approximations of id\`{e}les and id\`{e}le class group}\label{sec:fingen}

The global fundamental class of an extension of number fields is derived from the id\`{e}le class group, an object which is by nature ill-suited for explicit computations.
To remedy this situation, we recall an approach of Chinburg~\cite{Chi85} for constructing a finitely generated Galois module, which is cohomologically isomorphic to the id\`{e}le class group.
Since inflation maps in towers of number fields are a key ingredient in the construction of global fundamental classes,
we make the induced inflation maps on these finitely generated Galois modules explicit
in the second part of this section.

Throughout this section, we let $L/K$ be a normal extension of number fields with Galois group $G = \Gal(L/K)$.
We fix a finite set $S$ of places of $L$ satisfying (S1)--(S4).

\subsection{Finitely generated approximations}
We write $I_L$ for the group of id\`{e}les
and $C_L = I_L/L^\times$ for the id\`{e}le class group of $L$.
For a place $v$ of $L$ we set
\[
  U_{L_v} :=
  \begin{cases}
    \calO_{L_v}^\times, & \text{if } v \text{ is finite}, \\ L_v^\times, & \text{if } v \text{ is infinite}.
  \end{cases}
\]
For a set $S$ satisfying (S1)--(S4) we let
\[
  U_S = \prod_{v \in S} \{1\} \times \prod_{v \not\in S}U_{L_v}
\]
denote the $S$-unit id\`{e}les and define the $S$-id\`{e}le class group by
\[
  C_S(L) = I_L / L^\times U_S.
\]

\begin{lemma}\label{lem:fingen1}
The canonical projection $C_L \to C_S(L)$ induces isomorphisms $\tcoho^i(G, C_L) \simeq \tcoho^i(G, C_S(L))$ for all $i \in \Ze$.
\end{lemma}

\begin{proof}
By (S2) and (S3) the $G$-module $U_S$ is cohomologically trivial (see Subsection~\ref{subsec:finite places}), so the claim follows from the
short exact sequence
\[
  0 \lra U_S \lra C_L \lra C_S(L) \lra 0. \qedhere
\]
\end{proof}

Now let $I_{L,S} = \prod_{v \in S} L_v^\times$ be the subgroup of $S$-id\`{e}les and define
\[
  \CLS = \ILS / \ULS,
\]
where we write $\ULS = \calO_{L,S}^\times$ for the group of $S$-units of $L$.

\begin{lemma}\label{lem:fingen2}
The canonical inclusion $C_{L, S} \to C_S(L)$ induces isomorphisms $\tcoho^i(G, \CLS) \to \tcoho^i(G, C_S(L))$ for all $i \in \Ze$ .
\end{lemma}

\begin{proof}
By \cite[Ch.~VIII, (8.3.5)]{Neu08} we have a short exact sequence
\[
  0 \lra \CLS \lra C_S(L) \lra \cl_S(L) \lra 0.
\]
Thus the claim follows from (S4).
\end{proof}

Both for many theoretical and perhaps all computational purposes the $\ZG$-modules $\ILS$ and $\CLS$ are still unsuitable since they are not finitely
generated as $\ZG$-modules. In the sequel we follow the approach of Chinburg in \cite[Sec.~2]{Chi85} to remedy this by constructing finitely generated $\ZG$-modules with isomorphic cohomology groups.

For a subgroup $H$ of $G$ we write $S(H)$ for a fixed set of representatives of the $H$-orbits of $S$. For $v \in S$
we always choose $S(G_v)$ such that $v \in S(G_v)$.
For each place $v \in S(G)$ we set
\[
  L_v^f =
  \begin{cases}
   L_v^\times / X_v, & \text{if } v \text{ is finite}, \\  W_v, & \text{if } v \text{ is infinite},
 \end{cases}
\]
where $X_v$ and $W_v$ are chosen as in Section \ref{sec:local},
and define the $\ZG$-module
\[
  \ILSf = \sum_{v \in S(G)} \ind_{G_v}^G L_v^f.
\]
There is a canonical inclusion $\ULS \hookrightarrow \ILSf$ and we define $\CLSf = \ILSf / \ULS$. 
 
\begin{prop}[{\cite[Prop.~2.1]{Chi85}}]\label{prop:chinburg:iso}
The following holds:
\begin{enumerate}
\item[(i)] There are canonical isomorphisms
  $\tcoho^i(G, \ILSf) \simeq \tcoho^i(G, \ILS)$
  for all $i \in \Ze$.
\item[(ii)] There are canonical isomorphisms
   $\tcoho^i(G, \CLSf) \simeq \tcoho^i(G, \CLS)$
   for all $i \in \Ze$.
\end{enumerate}
In particular, there are canonical isomorphisms $\tcoho^i(G, \CLSf) \simeq  \tcoho^i(G, C_L)$ for all $i \in \Ze$.
\end{prop}

\begin{remark}\label{q-f diagram}
The connection between $\CLSf$ and $\CLS$ is established via the $\ZG$-modules,
\[ I_{L,S}^q = \bigoplus_{v \in S_f(G)} \ind_{G_v}^G L_v^f \oplus \bigoplus_{v \in S_\infty(G)} \ind_{G_v}^G(L_v^\times)  \quad\text{and}\quad C_{L,S}^q = I_{L,S}^q / \ULS \] 
which give rise to the following commutative diagram:
\begin{equation*}
  \xymatrix{
    0 \ar[r] & \ULS \ar[r] \ar@{=}[d] & \ILSf  \ar@{^{(}->}[d] \ar[r] & \CLSf \ar@{^{(}->}[d] \ar[r] & 0 \\
    0 \ar[r] & \ULS \ar[r] \ar@{=}[d] & I_{L,S}^q  \ar[r] & C_{L,S}^q \ar[r] & 0 \\
    0 \ar[r] & \ULS \ar[r] \ar@{=}[u] & \ILS  \ar@{>>}[u] \ar[r] & \CLS \ar@{>>}[u] \ar[r] & 0
  }
\end{equation*}
Proposition~\ref{prop:chinburg:iso} can then be derived from the long exact cohomology sequences associated to this diagram.
\end{remark}

\begin{remark}\label{rem:onlygenerator}
  Using the results from Section \ref{sec:local} as well as algorithms for computing $S$-unit groups
  (\cite[Sec. 7.4.2]{Coh00}), we can construct the finitely generated $\ZG$-module $C_{L, S}^f$.
  Applying Holt's algorithm~(\cite{Holt2006}) we can compute $\smash{\coho^2(G, C_{L, S}^f)}$
  in the sense of Remark~\ref{rem:holt}~(1). In particular, as this group is cyclic, we can determine an explicit 2-cocycle in
  $\smash{\cohoZ^2(G, C_{L, S}^f)}$, whose class generates $\smash{\coho^2(G, C_{L, S}^f)}$.

  The computation of an element $\smash{\alpha_{L/K}^f \in \coho^2(G, \CLSf)}$ such that $\smash{\alpha_{L/K}^f}$ is the image of the global
  fundamental class $\alpha_{L/K}$ under the isomorphism $\coho^2(G, C_L) \to \smash{\coho^2(G, \CLSf)}$ described above requires
  substantial additional work; see Section~\ref{computation of gfc}.
\end{remark}

\begin{remark}\label{do not redo}
With the chosen set $S$ and fixed subgroups  $X_v$ we have constructed an approximation $\CLS^f$, which allows us to explicitly compute $\coho^2(G, \CLSf)$.
For later applications, it will be helpful to be able to adjust these choices without redoing the whole computation.

\begin{enumerate}
\item   Assume that $T \supseteq S$ is a larger $G$-invariant set of places of $L$ satisfying (S1)--(S4).
  Note that in the application presented in Section \ref{sec:shafa} we are naturally forced to consider this situation; see Step~(1) in Algorithm~\ref{algo sha}.
  Under the assumption that all places in $T \setminus S$ are unramified, we will in Subsection \ref{increasing S} construct an embedding $\CLSf \to \CLTf$ inducing the natural isomorphism $\coho^2(G, \CLSf) \to \coho^2(G, \CLTf)$.
\item
    For each finite place $v \in S$ let $\tilde{X}_v \subseteq X_v$ be cohomologically trivial $\ZZ[G_v]$-modules such that $L_v^\times/\tilde X_v$ is finitely generated.
    Let $\tilde I_{L,S}^f$ and $\tilde C_{L,S}^f$ be defined similarly to $\ILSf$ and $\CLSf$ with $X_v$ replaced by $\tilde X_v$. Again, this situation naturally
    occurs in Step~(2) of Algorithm~\ref{algo sha}.
    Then the canonical projection $L_v^\times/\tilde{X}_v \to L_v^\times/X_v$
    induces a projection $\tilde{C}_{L,S}^f \to C_{L,S}^f$ and an isomorphism
    \[ \coho^2(G, \tilde{C}_{L, S}^f)
    \xrightarrow{\phantom{x}\cong\phantom{x}}
    \coho^2(G, C_{L, S}^f).\]
    For (1) as well as for (2) we can use the results of Subsection \ref{subsec:induced}, thus avoiding further invocation of Holt's algorithm.
\end{enumerate}
\end{remark}

\subsection{Computing $f$}\label{Computing f}
In this subsection we let $N/L/K$ be a tower of number fields such that both $N/K$ and $L/K$ are Galois. We set
$G := \Gal(L/K)$ and $\Gamma := \Gal(N/K)$. Let $S$ and $T$ be finite sets of places of $L$ and $N$, respectively.
Assume that both
satisfy (S1)--(S4) and that $S_N \sseq T$,
where $S_N$ denotes the set of places of $N$ lying above the places in $S$. Let $w \mid v$ be infinite places in $N/L$. Let $W_v^S$ and $W_w^T$ be
the submodules constructed in Subsection \ref{subsec:localcohom2}. Note that even in the case $N=L$ we cannot use $W_v^S = W_v^T$ since the construction depends on
$\ULS$ and $\ULT$, respectively.  For brevity, we will write $W_v =W_v^S$ and  $W_w =W_w^T$ in the sequel.
The goal of this subsection is to construct a homomorphism $f \colon W_v \lra W_w$ such that
\begin{equation}\label{inflation eq 5}
  \xymatrix{
    \ULS \ar[rr]^{\iota_v} \ar[d] && W_v \ar[d]^f \\
    \UNT  \ar[rr]^{\iota_w} && W_w
  }
\end{equation}
commutes. 
 We emphasize that the map $W_v \to W_w$ is not uniquely determined by the requirement that it induces the (unique) isomorphism
$\coho^2(G_v, W_v) \stackrel\simeq\to \coho^2(\Gamma_w, W_w)$. Furthermore, the map  $W_v \to W_w$ is not necessarily injective.

If $G_v = 1$ we have $W_v = \iota_v(\ULS)$ and we embed $W_v$ in $W_w$ via
\[
  W_v = \iota_v(\ULS) = \iota_w(\ULS)  \sseq  \iota_w(\UNT) \sseq W_w.
\]
So we may assume that $G_v = \{1, g\}$ is of order two. In this case $u$ is a real place and $w$ and $v$ are both complex. With $H := \Gal(N/L)$
we have
\[
  \langle g \rangle = G_v \simeq \Gamma_w H/H \simeq \Gamma_w \simeq \Gal(\IC/\IR).
\]
Let
\[
  W_w =  (\IZ, U_{N,T,\tor}) \oplus \bigoplus_{k=2}^{a'} \IZ[\Gamma_w] \lambda'_k \oplus \bigoplus_{l=1}^{b'} \IZ[\Gamma_w] h_l'.
\]
be the analogue of \eqref{W_v def} with
\[
  (\IZ, U_{N,T,\tor}) = \langle \theta' \rangle \oplus \IZ g_1', \quad g_1' = (0,1), \quad \langle \theta' \rangle = U_{N,T,\tor}
\]
and $gg_1' = (\theta',1)$.

For ease of notation, we again omit the maps $\iota_v$ and $\iota_w$ in our notation. 
For $i = 2, \ldots, a$, we have $g_i \in \ULS \sseq \UNT \sseq W_w$. Furthermore, $g_i > 0$ implies that
the class of $g_i$ is trivial in
\[
  \IR^\times / \IR_{>0} = \tcoho^0(G_v, L_v^\times) = \tcoho^0(\Gamma_w, N_w^\times) = \tcoho^0(\langle g \rangle, \IC^\times) =
  \tcoho^0(\langle g \rangle, W_w).
\]

Hence there exists an element $t_i \in W_w$ with $g_i = (1+g)t_i$ and we define
\[
  \lambda_i \longmapsto t_i
\]
for $i = 2, \ldots, a$. Note that for all other summands in \eqref{W_v def} the map $f \colon W_v \to W_w$ is already determined by the
commutativity of \eqref{inflation eq 5}.

\begin{remark}\label{Gv invariance}
    The map $f$ is $G_v$-equivariant. This is obvious for $G_v = 1$ and for $G_v = \{1,g\}$ it follows directly from the construction.
\end{remark}

So it finally remains to discuss the explicit computation of the elements $t_i$.
Let
\[
  t_i = x_0 g_0' + x_1 g_1' + \sum_{k=2}^{a'} x_k \lambda_k' + \sum_{l=1}^{b'} y_l h_l'
\]
with $g_0' = \theta'$ and indeterminates
\[
  x_0, x_1 \in \IZ, \quad x_k = x_k^{(1)} +x_k^{(2)}g \in \IZ[\Gamma_w] \text{ and } y_l =  y_l^{(1)} +y_l^{(2)}g \in \IZ[\Gamma_w].
\]
The only condition we have is
\begin{eqnarray*}
  g_i &=& (1+g)t_i \\
      &=& x_1g_1' + x_1gg_1' + \sum_{k=2}^{a'}x_k g_k' + \sum_{l=1}^{b'}y_l(1+g)h_l' \\
      &=& x_1g_0' + 2x_1g_1' + \sum_{k=2}^{a'}(x_k^{(1)} + x_k^{(2)}) g_k' + \sum_{l=1}^{b'}(y_l^{(1)} + y_l^{(2)}) (h_l' + gh_l').
\end{eqnarray*}
where the second equality follows from $(1+g)\theta' = 0$ and $(1+g)\lambda_k' = g_k'$,  
and the third one uses $gg_k' = g_k'$ and $gg_1' = (\theta',1)$.
Since we can solve the discrete logarithm problem in $\UNT$, we can explicitly compute the coefficients (in $\IZ$) in
\[
  g_i = b_0 g_0' + b_1 g_1' +  \sum_{k=2}^{a'} b_k g_k' + \sum_{l=1}^{b'} (b_l^{(1)}+b_l^{(2)}g) h_l'.
\]
It is now straightforward to write down a solution. We have to
solve
\begin{eqnarray*}
  x_1 &\equiv& b_0 \pmod{|U_{N,T,\tor}|}, \\
  2x_1 &=& b_1, \\
  x_k^{(1)} + x_k^{(2)} &=& b_k, \quad k = 2, \ldots, a', \\
  y_l^{(1)} + y_l^{(2)} &=& b_l^{(1)} =  b_l^{(2)}, \quad l = 1, \ldots, b'.
\end{eqnarray*}
Note first that $b_l^{(1)} = b_l^{(2)}$ since $g_i$ is fixed by $g$. So, for example, we may set
\[
  x_0 = 0, x_1 = \frac{b_1}{2},  x_k^{(1)} = b_k,  x_k^{(2)} = 0 \text{ and } y_l^{(1)} = b_l^{(1)},  y_l^{(2)} = 0.
\]
Indeed, since $g_i > 0$ is trivial in $\tcoho^0(\langle g \rangle, W_w)$, the $(\IZ, U_{N,T,\tor})$-component of $g_i$ is of the
form
\[
  (1+g) (c_0 (\theta', 0) + c_1 (0,1)) = c_1(\theta', 0) + 2c_1 (0,1)
\]
with integers $c_0$ and $c_1$. Hence we have $b_1 = 2c_1$ and $b_0 \equiv c_1 \bmod{\lvert U_{N,T,\tor}\rvert}$,
so that the conditions above are satisfied for $x_1 = c_1$ and $x_0 = 0$.

\subsection{Increasing $S$}\label{increasing S}
We now consider the situation alluded to in Remark~\ref{do not redo}~(1).
Recall that $T \supseteq S$ is a $G$-invariant set of places of $L$ satisfying (S1)--(S4) such that all places in $T \setminus S$ are unramified.

  We now describe the map $\CLSf \to \CLTf$ inducing the isomorphism
$\coho^2(G, \CLSf) \to \coho^2(G, \CLTf)$. We keep the chosen groups $X_v$ for the finite places $v \in S$ and choose compatible
  orbit representatives for $S$ and $T$. If $v \in T \setminus S$, then $v$ is finite and unramified in $L/K$, and hence we may choose
  $X_v = U_{L_v}$ (see Subsection~\ref{subsec:finite places}). The corresponding new local factor is therefore
    $L_v^\times/X_v = L_v^\times/U_{L_v} \simeq \Ze$,
  where the isomorphism is induced by the normalized valuation $L_v^\times \to \Ze$.
  At the archimedean places the modules $W_v$ depend on the set of places under consideration. We write them as $W_v^S$ and $W_v^T$.
  Applying the construction from Subsection~\ref{Computing f} with $N=L$ gives
  $G_v$-equivariant maps $W_v^S \to W_v^T$ that are compatible with the inclusion
  $\ULS \to \ULT$ as in diagram~\eqref{inflation eq 5}.
  Together with the identity maps on the finite local factors corresponding to $v \in S_f(G)$, and the zero maps on summands $\ind_{G_v}^G L_v^\times/X_v$, $v \in T(G) \setminus S(G)$,
  these maps define a $G$-equivariant homomorphism $\iota_{S,T}^f \colon \ILSf \longrightarrow \ILTf$.

  The diagram
  \[
    \xymatrix{
      \ULS \ar[r] \ar@{^{(}->}[d] & \ILSf \ar[d]^{\iota_{S,T}^f} \\
      \ULT \ar[r] & \ILTf
    }
  \]
  commutes. Indeed, an $S$-unit has valuation zero at every place in $T \setminus S$, which is precisely its image in each of the new
  summands $\ind_{G_v}^G L_v^\times/X_v$, $v \in T(G) \setminus S(G)$. The compatibility at the archimedean places follows from the chosen maps $W_v^S \to W_v^T$.
  Consequently, $\iota_{S,T}^f$ induces a homomorphism
  \[
    \overline\iota_{S,T}^f \colon \CLSf = \ILSf/\ULS \longrightarrow \ILTf/\ULT = \CLTf.
  \]
  Under the canonical identifications of Proposition~\ref{prop:chinburg:iso}, the induced map
  \[
    (\overline\iota_{S,T}^f)^* \colon \coho^2(G,\CLSf) \stackrel{\simeq}{\longrightarrow} \coho^2(G,\CLTf)
  \]
  is the natural isomorphism.

\subsection{Computing inflation maps}\label{f-inflation}
In this subsection we let $N/L/K$ be a tower of number fields such that both $N/K$ and $L/K$ are Galois. We set
$G := \Gal(L/K)$ and $\Gamma := \Gal(N/K)$. Let $S$ and $T$ be finite sets of places of $L$ and $N$, respectively.
Assume that both
satisfy (S1)--(S4) and that $S_N \sseq T$,
where $S_N$ denotes the set of places of $N$ lying above the places in $S$. Assume that we have computed finitely generated Galois modules
$\CLSf$ and $\CNTf$, as well as the associated second cohomology groups. The goal of this subsection is to compute the dotted map in
\begin{equation}\label{inflation eq 0}
  \xymatrix{
    \coho^2(G, \CLSf) \ar@{.>}[rr]^{} \ar[d]^\simeq && \coho^2(\Gamma, \CNTf) \ar[d]^\simeq \\
    \coho^2(G, C_L) \ar[rr]^{\inf_G^\Gamma} && \coho^2(\Gamma, C_N)
  }
\end{equation}
which by abuse of notation we will also denote by $\inf_G^\Gamma$.

By the results of Subsection \ref{increasing S} we may add places of $L$ to $S$
  to obtain a larger set $S'$ and an isomorphism $\coho^2(G, \CLSf) \lra \coho^2(G, C_{L,S'}^f)$
avoiding the expensive computation of $\coho^2(G, C_{L,S'}^f)$. Hence, without loss of generality, we assume $T = S_N$ in the sequel. We then 
choose orbit representatives $T(\Gamma)$ such that for all $w \in T(\Gamma)$ the place $v = w|_L$
 is contained in $S(G)$. We fix $w \mid v$ with $w \in T(\Gamma)$ and $v \in S(G)$. If $v$ is an
infinite place, we let $f_{w|v} \colon W_v \lra W_w$ denote a map as constructed in Subsection \ref{Computing f}
which is compatible with the natural embeddings of $\ULS$ and $\UNT$, respectively.
If $v$ is a finite place, we assume for the moment that $X_v \sseq X_w$. Then we have a canonical map
\begin{equation}\label{inflation eq 2}
  L_v^\times / X_v \lra N_w^\times/X_w.
\end{equation}
The maps \eqref{inflation eq 2} together with the maps $f_{w|v}$ can be used to construct an additive map
\[
  \xymatrix{
    \ILSf \ar[d]^F  & = & \bigoplus\limits_{v \in S_\infty(G)} \ind_{G_v}^G W_v \oplus \bigoplus\limits_{v \in S_f(G)} \ind_{G_v}^G L_v^\times / X_v \\
    \INTf & = & \bigoplus\limits_{w \in T_\infty(\Gamma)} \ind_{\Gamma_w}^\Gamma W_w \oplus
    \bigoplus\limits_{w \in T_f(\Gamma)} \ind_{\Gamma_w}^\Gamma N_w^\times / X_w
}
\]
which is compatible with $\Gamma \ra G$ in the sense of \cite[VII, \S 5]{Ser79}.
The details of the construction of $F$ are given in Appendix \ref{f-induction}.

The map $F$ induces an additive map
\[
  \bar F \colon \CLSf = \ILSf / \ULS \lra \INTf / \UNT = \CNTf
\]
which again is compatible with $\Gamma \ra G$. 
Using Remark \ref{q-f diagram} together with the commutativity of the right rectangle in diagram \eqref{induction eq 6} of Appendix \ref{f-induction},
it is now straightforward to verify that the induced map
\begin{equation}\label{F star bar}
    \bar F^\ast \colon \coho^2(G, \CLSf) \lra \coho^2(\Gamma, \CNTf)
\end{equation}
is the (unique) inflation map making diagram \eqref{inflation eq 0} commutative. We note that the
maps $F$ and $\bar F$ are not uniquely determined by the uniqueness of  $\bar F^\ast$.

It remains to eliminate the assumption $X_v \sseq X_w$. From the constructions in Subsection \ref{X_v finite case}
it is clear that for arbitrary $X_v$ we can always find $X_v' \sseq X_v \cap X_w$. Then we have a canonical surjective map
\[
  \xymatrix{
    {I'}_{L,S}^{f} \ar@{->>}[d]  & = & \bigoplus\limits_{v \in S_\infty(G)} \ind_{G_v}^G W_v \oplus
    \bigoplus\limits_{v \in S_f(G)} \ind_{G_v}^G L_v^\times / X_v' \\
    \ILSf  & = & \bigoplus\limits_{v \in S_\infty(G)} \ind_{G_v}^G W_v \oplus
    \bigoplus\limits_{v \in S_f(G)} \ind_{G_v}^G L_v^\times / X_v
  }
\]
and a commutative diagram
\[
  \xymatrix{
    0 \ar[r]  &  \ULS  \ar[r] \ar[d]^= & {I'}_{L,S}^{f} \ar[r] \ar@{->>}[d] &  {C'}_{L,S}^{f}  \ar[r] \ar@{->>}[d]^p & 0 \\
    0 \ar[r]  &  \ULS  \ar[r]  & I_{L,S}^{f} \ar[r]  &  C_{L,S}^{f}  \ar[r]  & 0 .
  }
\]
Using the right vertical map $p$, we can compute an isomorphism of finitely generated abelian groups
\[
  p^* \colon \coho^2(G,  {C'}_{L,S}^{f}) \stackrel{\simeq}{\lra}  \coho^2(G,  C_{L,S}^{f})
\]
using the methods of Holt \cite{Holt2006}. Hence we can also explicitly compute the inverse of $p^*$ and obtain a commutative diagram
\[
  \xymatrix{
    \coho^2(G, {C'}_{L,S}^{f}) \ar[rr]^{p^*} \ar[d]^{\inf_G^\Gamma} &&  \coho^2(G, C_{L,S}^{f})  \ar@{.>}[dll]^{\inf_G^\Gamma \circ p^{* -1}} \\
    \coho^2(\Gamma, \CNTf) 
  }
\]
where the dotted map is explicitly computable. It is now routine to verify that $\inf_G^\Gamma \circ p^{* -1}$ makes \eqref{inflation eq 0}
commutative.

\section{Computation of the global fundamental class}\label{computation of gfc}

We now describe the computation of the global fundamental class.
For the theoretical background see~\cite{MR220697}.
Throughout this section, we fix a normal extension of number fields $L/K$
of degree $n$ with Galois group $G$, together with a finite set $S$ of places of $L$ satisfying (S1)--(S4) as in Subsection~\ref{Choosing S}.
Let $\inv_{L/K} \colon \coho^2(G, C_L) \lra \frac{1}n \Ze/\Ze$ denote the invariant map of global class field theory.
By our assumption on $S$, the invariant map   $\inv_{L/K}$ induces canonical isomorphisms
\begin{align*}
  \inv_C &\colon \coho^2(G, C_{L,S}) \lra \frac 1 n \Ze/\Ze, \\
  \inv_C^f &\colon \coho^2(G, C_{L,S}^f) \lra \frac 1 n \Ze/\Ze.
\end{align*}
By definition, the cohomology class $\alpha_{L/K} \in \coho^2(G, C_L)$ with
$\inv_{L/K}(\alpha_{L/K}) =\tfrac 1 n + \Ze$ is the global fundamental class of the extension $L/K$. 
By abuse of notation, we will also use $\alpha_{L/K}$ to denote the image of the fundamental class in $\coho^2(G, C_{L,S})$ and $\coho^2(G, \smash{C_{L, S}^f})$, respectively.
Our aim is to algorithmically determine $\alpha_{L/K}$, by which we mean finding a $2$-cocycle $c \colon G \times G \to \smash{C_{L,S}^f}$ representing the fundamental class $\alpha_{L/K}$ in $\coho^2(G, \smash{C_{L,S}^f})$.

\subsection{Using the semi-local invariant map}
 
In the following we set $n_v = |G_v|$ for each place $v$ of $L$.
The isomorphism
\[
  g \colon \coho^2(G, \ILS) = \bigoplus_{v \in S(G)} \coho^2(G, \ind_{G_v}^G L_v^\times) \stackrel{\simeq}{\lra}
  \bigoplus_{v \in S(G)} \coho^2(G_v, L_v^\times)
\]
defined by Shapiro's lemma  together with the local invariant maps 
\[
  \inv_v \colon {\coho^2(G_v, L_v^\times)} \to \frac{1}{n_v}\Ze/\Ze \sseq \frac 1 n\Ze/\Ze \]
induces the \textit{semi-local invariant map}
\begin{equation}\label{def inv_I}
  \inv_I \colon {\coho^2(G, \ILS)} \lra \frac{1}{n}\Ze / \Ze, \qquad
  \alpha \longmapsto \sum_{v \in S(G)} \inv_{v}(j_v(\alpha)),
\end{equation}
where $j_v \colon {\coho^2(G, \ILS)} \to \coho^2(G_v, L_v^\times)$ is the composite of $g$ and the projection onto the $v$-component.
Then the diagram
\begin{equation}\label{inv map diagram}
  \xymatrix{
    \coho^2(G, \ILS) \ar[rr]^{\inv_I} \ar[d]^f && \frac{1}{n}\Ze / \Ze \\
    \coho^2(G, \CLS) \ar[urr]_{\inv_C}
  }
\end{equation}
where $f$ is the canonical map, is commutative by \cite[(6.7) Satz]{Neu11}.

We recall that by the results of Section \ref{sec:local} we have very efficient algorithms to compute
the local fundamental classes $\alpha_v^f = \alpha_{L_v/K_u}^f \in \coho^2(G_v, L_v^f)$. However, since $f$ (or equivalently $\inv_I$) is in general not surjective, 
it is in general not possible to compute the global fundamental class solely from the knowledge of the the local fundamental classes.
We will explicitly describe the image of $f$ and $\inv_I$ in terms of the global fundamental class $\alpha_{L/K}$ and the local fundamental
classes $\alpha_v^f$. As a consequence, we will obtain a quite efficient algorithm which computes $\alpha_{L/K}^d$ where
\begin{equation}
d = d_S := \gcd(r_v \mid v \in S) = \gcd(r_v \mid v \in S(G)).
\end{equation}
Here $r_v := [G : G_v]$ denotes the number of places of $L$ lying above $u =v|_K$.

\begin{prop}\label{prop:alphad}
The following hold:
\begin{enumerate}
\item 
  $\operatorname{im}(\inv_I) = \frac d n \Ze/\Ze$.
\item
  For $a_v \in \Ze$ with $\sum_{v \in S(G)}a_vr_v = d$ the element $\alpha \in \coho^2(G, I_{L, S})$ with
  \[ j_v(\alpha) = \alpha_{L_v/K_u}^{a_v} \]
  satisfies
  \[ f(\alpha) = \alpha_{L/K}^d \]
\end{enumerate}
\end{prop}

\begin{proof}
  (1) The image $\operatorname{im}(\inv_I)$ is the sum of the images of $\inv_v$, $v \in S(G)$, inside $\tfrac 1 n \Ze/\Ze$. Since each $\inv_v$ is surjective with image $\tfrac 1 {n_v}\Ze/\Ze = \tfrac {r_v}{n}\Ze/\Ze$, the claim follows.

  (2) This follows from
  \begin{align*} \inv_C(f(\alpha)) &= \inv_I(\alpha) = \sum_{v \in S(G)} \inv_{v}(j_v(\alpha)) \\
            &= \sum_{v \in S(G)} \inv_{v}(\alpha_{L_v/K_u}^{a_v}) 
= \sum_{v \in S(G)} a_v \cdot \left(\frac{1}{n_v} + \Ze\right) \\ 
            &= \sum_{v \in S(G)} a_v \cdot \left(\frac{r_v}{n} + \Ze\right) 
            = \frac{d}{n} + \Ze \\
            &= \inv_C(\alpha_{L/K}^d).\qedhere
    \end{align*}
\end{proof}

By Propositions~\ref{prop:chinburg:iso},
we have an isomorphism $\coho^2(G, \ILS) \simeq  \coho^2(G, \ILSf)$ and, in fact, we do not compute
$\alpha_v \in  \coho^2(G_v, L_v^\times)$ but $\alpha_v^f \in  \coho^2(G_v, L_v^f)$.
The local invariant maps induce isomorphisms $\inv_v^f \colon \coho^2(G_v, L_v^f) \lra \frac{1}{n_v}\Ze / \Ze$ and thus a homomorphism
\[
  \inv_I^f \colon {\coho^2(G, \ILSf)} \lra \frac{1}{n}\Ze / \Ze
\]
defined analogously as in \eqref{def inv_I}.

\begin{remark}
  Note that the computation of $ \inv_I^f$ requires making Shapiro's lemma explicit, that is, for each $v \in S(G)$ we have to make the isomorphism
  \[
    s_v \colon \coho^2(G, \ind_{G_v}^G L_v^f) \stackrel\simeq\lra \coho^2(G_v, L_v^f)
  \]
  computable as a map of abstract finite abelian groups. To that end we identify $\ind_{G_v}^G L_v^f$ with $\ZG \tensor_\ZGv L_v^f$, which explicitly means
  that we fix a set of coset representatives $\sigma_1 = 1, \sigma_2, \ldots, \sigma_{r_v}$ of $G/G_v$ and write each element $x \in \ind_{G_v}^G L_v^f$ in the form
  \[
    x = \sum_{i=1}^{r_v} \sigma_i \tensor x_i 
  \]
  with uniquely determined elements $x_i \in L_v^f$.
  We then define $\pi_{v,1} \colon \ind_{G_v}^G L_v^f \lra L_v^f$ by $\pi_{v,1}(x) = x_1$. If now $c \in \cohoZ^2(G, \ind_{G_v}^G L_v^f)$
  represents $\bar c \in \coho^2(G, \ind_{G_v}^G L_v^f)$, then $s_v(\bar c)$ is represented by $\pi_{v,1} \circ \mathrm{res}^G_{G_v}(c)$.
\end{remark}

\begin{algorithm}\label{rem:alphad}
  Given a normal extension of number fields $L/K$ with Galois group $G$ and a finite set of places $S$ of $L$ satisfying (S1)--(S4),
  the following steps determine $\smash{\alpha_{L/K}^d \in \coho^2(G, \CLSf)}$, where $d = \gcd(r_v \mid v \in S)$:
\begin{enumerate}
  \item
    For each place $v \in S(G)$, determine a realization for $\coho^2(G_v, L_v^f)$ and the fundamental class $\smash{\alpha_v^f \in \coho^2(G_v, L_v^f)}$
    (using the methods of  Section \ref{sec:local}).
  \item
    Determine a realization for $\smash{\coho^2(G, \ILSf)}$, the map $\inv_I^f$ and $\smash{\alpha \in \coho^2(G, \ILSf)}$ as in Proposition~\ref{prop:alphad}~(2) (more precisely, an element of $\smash{\cohoZ^2(G, \ILSf)}$ representing $\alpha$).
  \item
    Determine $\alpha_{L/K}^d$ as the image of $\alpha$ under the canonical map $\smash{\coho^2(G, \ILSf) \to \coho^2(G, \CLSf)}$.
\end{enumerate}
\end{algorithm}

\begin{remark}
  If $d = 1$, we obtain the global fundamental class (this is a generalization of \cite[Sec. 3.2.1]{DebPhd},
  where the special case $r_v = 1$ for some $v \in S_f$ was considered).
\end{remark}

\subsection{Constructing the global fundamental class}\label{constructing the gfc}

To obtain the fundamental class of $L/K$ itself, we will now assume that we are given an auxiliary normal
extension $N/K$ satisfying the following condition:

\begin{eqnarray}\label{conditionN}
  (a) && L\subseteq N \text{ with } [N : L] = m, \nonumber \\
  (b) && S_N \text{ satisfies (S1)--(S4) for } N/K, \\
  (c) && \alpha_{N/K}^{m} \in \coho^2(\Gamma, C_{N, S_N}^f) \text{ is computable}. \nonumber
\end{eqnarray}
Here $\Gamma = \Gal(N/K)$ and $S_N$ is the set of places of $N$ above the places in $S$.

Assuming that we have such an auxiliary extension $N/K$, the fundamental class $\alpha_{L/K}$ can be computed as follows.
The inflation map discussed in Subsection \ref{f-inflation}  induces a commutative diagram
    \begin{equation*}
  \xymatrix{
    \coho^2(G, \CLSf) \ar[rr]^{\inv_C} \ar[d]^{\inf_G^\Gamma} && \frac{1}{|G|}\Ze / \Ze \ar[d]\\
    \coho^2(\Gamma, C_{N, S_N}^f) \ar[rr]^{\inv_C} && \frac{1}{|\Gamma|}\Ze / \Ze
  }
\end{equation*} 
where the right vertical map is the canonical inclusion. We thus obtain
  \[
    \inf_G^\Gamma(\alpha_{L/K}) = \alpha_{N/K}^{[N : L]} = \alpha_{N/K}^{m},
  \]
  so that it just remains to compute the unique pre-image of $\alpha_{N/K}^{m}$ under the inflation map,
  which was described in Subsection \ref{f-inflation}.
  Before discussing the existence of auxiliary extensions satisfying~\eqref{conditionN}, we summarize the algorithm for the computation of the global fundamental class:
  
\begin{algorithm}\label{alg:main}
  Given a normal extension of number fields $L/K$ with Galois group $G$, a finite set of places $S$ of $L$
  satisfying (S1)--(S4), and an extension $N/K$ satisfying Condition~\eqref{conditionN},
  the following steps determine the fundamental class $\alpha_{L/K} \in \smash{\coho^2(G, \CLSf)}$:
  \begin{enumerate}
    \item
      Determine the finitely generated $\Ze[\Gamma]$-module $\smash{C_{N, S_N}^f}$.
    \item Determine a realization of $\smash{\coho^2(\Gamma, C_{N, S_{N}}^f)}$ and
      $\smash{\alpha_{N/K}^{m} \in \coho^2(\Gamma, C_{N, S_N}^f)}$ (using either (1) or (2) as described below).
    \item Determine a realization of $\smash{\coho^2(G, \CLSf)}$ and compute the map 
      \[
        \inf_G^\Gamma \colon \coho^2(G, \CLSf) \lra \coho^2(\Gamma, C_{N, S_{N}}^f)
      \]
      as described in Subsection \ref{f-inflation}.
    \item Determine $\alpha_{L/K}$ as the preimage of $\alpha_{N/K}^{m}$ under $\inf_G^\Gamma$.
  \end{enumerate}
\end{algorithm}

In the following we describe two scenarios in which \eqref{conditionN} is satisfied.
The first scenario is the important ingredient for our new algorithm.
For the sake of comparison, we also describe the classical scenario.

  \begin{enumerate}
    \item
    In this case we assume that we have a Galois extension $N/K$ with $L \sseq N$ and
    \begin{equation}\label{better N}
      [N:L] = m, \qquad
      \gcd( \left| \Gamma/\Gamma_w\right| \colon w \in S_N)\mid m.
    \end{equation}
    Writing $g$ for the gcd in~\eqref{better N}, we apply Algorithm~\ref{rem:alphad} to compute $\alpha_{N/K}^g$.
    Raising this to the power $m/g$ gives $\alpha_{N/K}^m$.
    In many cases
    the heuristic approach of Subsection \ref{existence of N} below yields such a field $N/K$.
Note that $\left| G/G_v \right|$ always divides $\left| \Gamma/\Gamma_w\right|$ for $w \mid v$, so that
    $ \gcd( \left| \Gamma/\Gamma_w\right| \colon w \in S_N)$ is always a multiple of $\gcd( \left| G/G_v \right| \colon v \in S)$.
    Hence $m = d = \gcd( \left| G/G_v \right| \colon v \in S)$ is optimal if we want to achieve \eqref{better N}.
    For this choice, \eqref{better N} is equivalent to equality of the gcd with $d$.

  \item
    This is the classical construction of \cite[Algorithm~3.13]{DebPhd}.
    Take a cyclic extension $L'/K$ of degree $[L':K] = n = [L:K]$,
    set $G' := \Gal(L'/K)$, and let $S'$ be the set of places of $L'$ lying over the places $v|_K, v \in S$.
    Choose a place $v'_0$ of $L'$ with full decomposition group $G'$, and put $N=LL'$.
    Enlarge $S$, if necessary, so that $S_N$ satisfies (S1)--(S4) and $v'_0\in S'$.
    The local fundamental class at $v'_0$ then determines
    $\alpha_{L'/K}\in\coho^2(G',C_{L',S'}^f)$.
    We then have a diagram
\begin{equation*}
  \xymatrix{
    & & N := LL' \ar@{-}[d]^{m} \ar@{-}[lld]^{m} \\
    L \ar@{-}[d]^{m}& & L' \ar@{-}[lld]^{m} \\
    E \ar@{-}[d] & & \\
    K &&
  }
\end{equation*}\\\\
    with $E := L \cap L'$ and $m = [L:E]$. We then have $\alpha_{N/K}^{m} = \inf_{G'}^\Gamma (\alpha_{L'/K})$, so that it just remains to compute
    the inflation map $\inf_{G'}^\Gamma$.
  \end{enumerate}

  We now compare the auxiliary extensions used in constructions~(1) and~(2).
  We show that construction~(1) can use the same auxiliary field as construction~(2).

  \begin{prop}\label{prop:cyclic-auxiliary-comparison}
    Let $L/K$ and $L'/K$ be finite Galois extensions of degree $n$,
    and suppose that $L'/K$ has a place with full decomposition group.
    Put $N_0=LL'$.
    Enlarge $S$, if necessary, so that $S_{N_0}$ satisfies (S1)--(S4)
    and contains a place whose restriction to $L'$ has decomposition group $\Gal(L'/K)$.
    Then
    \[
      \gcd([\Gal(N_0/K):\Gal(N_0/K)_w]\colon w\in S_{N_0})\mid[N_0:L].
    \]
    Thus $N_0$ itself satisfies~\eqref{better N} and can be used in construction~(1).
  \end{prop}

  \begin{proof}
    Choose a place $w\in S_{N_0}$ whose restriction to $L'$ has full decomposition group.
    Restriction maps $\Gal(N_0/K)_w$ onto $\Gal(L'/K)$, so
    \[
      [\Gal(N_0/K):\Gal(N_0/K)_w]\mid[N_0:L']=[N_0:L].
    \]
    The gcd in the statement divides this index, proving the claim.
  \end{proof}

  The following example shows that construction~(1) can use an auxiliary field of strictly smaller degree than construction~(2).

  \begin{remark}\label{rem:smaller-auxiliary-field}
      Let $G = A_4$ be the alternating group of order $12$.
      Then any auxiliary field $L' \neq L$ from construction~(2) satisfies $[N : K] \geq 48$, where $N = L L'$.
      For in this case $L \cap L'$ is a proper normal subfield of $L/K$ and therefore satisfies $[L : L \cap L'] \in \{4, 12\}$. 
      This implies the claim about the degree of the compositum.

      On the other hand, the auxiliary fields $N$ from construction~(1) can be as small as $[N : K] = 24$.
      For a concrete example let $K = \QQ$ and consider the $A_4$-field $L$ defined as the splitting field of
      $f = x^4 - x^3 - 7x^2 + 2x + 9$.
      The field $L$ is totally real with discriminant $163^8$.
Set $N=L(\sqrt 5 )$.
    Since $L$ has no quadratic subfield, we have
    $\Gamma =\Gal(N/\QQ)\cong A_4\times C_2$ and $[N:L]=2$.
    The decomposition groups in $N/\QQ$ at $5$ and $163$
    are isomorphic to $C_2\times C_2$ and $C_6$, respectively,
    and have indices $6$ and $4$.

    Choose $S$ to contain all places of $L$ above $5$, $163$, and infinity,
    and enlarge it so that $S_N$ satisfies (S1)--(S4) for $N/\Qu$.
    The only finite primes ramified in $N/\Qu$ are $5$ and $163$.
    At every other finite prime the decomposition group is cyclic of order dividing $6$,
    so its index in $\Gamma$ is even. Since in addition the infinite decomposition groups are trivial, we obtain
    \[
      \gcd([\Gamma:\Gamma_w]\colon w\in S_N) = 2 = [N:L].
    \]
    This equality is preserved under any further enlargement of $S$.
    Similarly, $d_S=\gcd([G:G_v]\colon v\in S)=2$, so this auxiliary degree is optimal.
    Construction~(1) therefore computes $\alpha_{L/\Qu}$ using the field $N$ of degree $24$.
  \end{remark}

  In construction~(1) the value $d$ depends in fact on the chosen set $S$. Nevertheless
  \[ d_{\mathrm{best}} = \gcd([G:G_v] \colon v \text{ a place of } L) \]
  is the smallest possible value of $d$.
  We now show that for this smallest value of $d$, there need not exist an auxiliary extension from construction~(1), that is,
  an extension $N$ with $[N:L]=d_{\mathrm{best}}$ satisfying~\eqref{better N}.

  \begin{remark}\label{rem:no-optimal-auxiliary-field}
    Consider $K = \QQ$ and the elementary abelian extension $L = \QQ(\sqrt{17}, \sqrt{19}, \sqrt{-13})$ of $K$, of degree $8$.
    The ramification index and inertia degree above $13$ are both equal to $2$, and hence $[G : G_v] = 2$ for every place $v$ lying above $13$.
    The remaining ramified primes are $2, 17$ and $19$, all with ramification index $2$ and inertia degree $1$.
    At every unramified finite place the decomposition group is cyclic and hence has order at most $2$, since $G \cong C_2^3$. The infinite decomposition groups also have order $2$.
    Thus every completion of $L/\QQ$ away from $13$ has degree at most $2$, and $d_S = d_{\mathrm{best}} = 2$ for any set of places satisfying (S1)--(S4).
    We now show that any quadratic extension $N/L$ with $N/\QQ$ Galois satisfies $d_{S_N} = 4$.

    Write $G = \langle a, b, c\rangle$, where $a$, $b$ and $c$ change the sign of $\sqrt{19}$, $\sqrt{17}$ and $\sqrt{-13}$, respectively, and fix the other two square roots.
    All decomposition and inertia groups below are taken with respect to $\QQ$.
    Local square-class calculations give
    \[
      D_{13} = \langle a, c \rangle, \qquad I_{13} = \langle c \rangle,
      \qquad D_{19} = I_{19} = \langle a \rangle.
    \]
    Let $\Gamma = \Gal(N/\QQ)$ and let $\pi \colon \Gamma \to G$ be restriction.
    Its kernel has order $2$ and is therefore central in $\Gamma$.
    In particular, if a nontrivial element of $G$ has one preimage under $\pi$ of order $2$, then both of its preimages have order $2$.

    We show that every preimage of $a$ and every preimage of $c$ under $\pi$ has order $2$.
    Let $w \mid 19$ be a place of $N$. Then $N_w/\QQ_{19}$ is Galois of degree at most $4$, and its ramification index is $2$ or $4$.
    If the ramification index were $4$, the extension would be totally and tamely ramified of degree $4$.
    Its inertia group would then embed into $\mathbb F_{19}^{\times}$, which is impossible since $4\nmid18$.
    Hence $\lvert I_w \rvert = 2$. Since $I_w$ maps onto $I_{19} = \langle a \rangle$, its nontrivial element is a preimage of $a$ of order $2$, so every preimage of $a$ has order $2$.
    After embedding $N$ into $\CC$, complex conjugation defines an element of $\Gamma$ of order $2$ restricting to $c$. Thus every preimage of $c$ also has order~$2$.

    Now let $w \mid 13$ be a place of $N$ and $v = w|_L$. We show that $[N_w : \QQ_{13}] = 4$.
    Since $13\nmid[N:\QQ]=16$, the extension $N_w/\QQ_{13}$ is tamely ramified, so its inertia group is cyclic, say $I_w = \langle \tau \rangle$.
    Restriction maps $I_w$ onto $I_v = \langle c \rangle$, so $\pi(\tau) = c$.
    Hence $\tau$ has order $2$, and the ramification index of $N_w/\QQ_{13}$ is $2$.
    Choose $\sigma \in D_w$ inducing the Frobenius automorphism $x\mapsto x^{13}$ on the residue field at $w$.
    Then $\pi(\sigma) \in D_v$ induces Frobenius on the residue field at $v$.
    Since $a$ induces the same residue field automorphism and $I_v = \langle c \rangle$, we have $\pi(\sigma) \in aI_v = \{a, ac\}$.
    Replacing $\sigma$ by $\tau\sigma$ if necessary ensures that $\pi(\sigma)=a$.
    Thus $\sigma$ has order $2$, so the inertia degree of $N_w/\QQ_{13}$ divides $2$.
    It is already divisible by the inertia degree $2$ of $L_v/\QQ_{13}$, and hence equals $2$.
    Together with the ramification index $2$, this gives $[N_w:\QQ_{13}]=4$.

    At every other place $p$ of $\QQ$, we have $[N_w:\QQ_p]\leq 2[L_v:\QQ_p]\leq4$ for $w\mid v\mid p$.
    Since $|\Gamma|=16$, every index $[\Gamma:D_w]$ is divisible by $4$, with equality above $13$.
    As $S_N$ contains the places above $13$, it follows that $d_{S_N}=4$.
  \end{remark}

  \begin{remark}\label{rem:Nisbetter}
Although Remark~\ref{rem:no-optimal-auxiliary-field} shows that \eqref{better N} need not be satisfiable
    with $[N:L]=d_{\mathrm{best}}$, we investigated how often this condition could be satisfied
    at the optimal relative degree for a large sample of fields with $K=\QQ$.
    More precisely, we considered every nontrivial finite group $G$ of
    order at most $16$. For each such $G$ and each signature occurring among Galois
    extensions of $\QQ$ with group $G$, we selected from the LMFDB~\cite{lmfdb} the
    $10\,000$ such fields with the smallest absolute discriminants.
    If fewer than $10\,000$ such fields were listed, we included all of them.
    The sample comprises $202\,952$ fields in total.

    For each field $L$ in this sample, we performed the following steps:
    \begin{enumerate}
      \item
        We computed $d_{\mathrm{best}}$ and chose a finite $G$-invariant set $S$
        containing the ramified and archimedean places such that
        $\gcd([G:G_v]\colon v\in S)=d_{\mathrm{best}}$.
      \item
        For $d_{\mathrm{best}}>1$, we used the search of
        Subsection~\ref{existence of N} to construct abelian extensions $N/L$
        of degree $d_{\mathrm{best}}$ that are Galois over $\QQ$. We recorded
        \[
          d_{\min}=\min_{N\text{ tested}}
          \gcd([\Gal(N/\QQ):\Gal(N/\QQ)_w]\colon w\in S_N).
        \]
      \item
        We stopped when $d_{\min}=d_{\mathrm{best}}$ or when ten distinct
        candidates had attained the current minimum.
    \end{enumerate}

    For $171\,859$ fields, $d_{\mathrm{best}}=1$ and no auxiliary extension
    was needed. The search attained $d_{\min}=d_{\mathrm{best}}$ for
    $30\,918$ of the $31\,093$ fields that required an auxiliary extension
    ($99.44\%$). Together these account for $202\,777$ fields
    ($99.91\%$ of the sample). For the remaining $175$ fields, $d_{\min}$
    exceeded $d_{\mathrm{best}}$ by a factor of $2$ in $174$ cases and by
    a factor of $4$ in one case.
  \end{remark}

\subsection{Construction of auxiliary extensions}\label{existence of N}

We now describe a heuristic approach to construct a Galois extension $N/K$ with $L \subseteq N$ and $[N:L]=m$ satisfying \eqref{better N}, with $S_N$ satisfying (S1)--(S4), and hence satisfying Condition~\eqref{conditionN}.
The main idea is to construct $N$ as an abelian extension of $L$ using algorithmic class field theory~\cite{Cohen2008, FHS2019}, since in this case it is easy to check whether $N/K$ is normal. More precisely, assume that $N/L$ corresponds to a $G$-invariant modulus $\mathfrak{m}$ and
ray class subgroup $H \subseteq \Cl_{\mathfrak m}$.
Then $N/K$ is normal if and only if $H$ is $G$-invariant; see~\cite[Proposition 15]{FHS2019}. To find $N$, we proceed as follows:

\begin{enumerate}
\item 
  Choose a $G$-invariant modulus $\mathfrak{m}$ of $L$. This amounts to choosing a $G$-invariant set of infinite places of $L$ and a $G$-invariant ideal $\mathfrak{m}_0 $ of $\mathcal{O}_L$. (For example, $\mathfrak{m}_0= a \mathcal{O}_L$, where $a \in \ZZ$ is an integer).
\item
  List the $G$-invariant subgroups of the ray class group $\Cl_{\mathfrak{m}}$ of index $m$.
  For each such subgroup $H$ and the corresponding extension $N/K$, determine $\gcd(\lvert \Gamma / \Gamma_w \rvert : w \in S_N)$.
  Note that since $\lvert \Gamma_w \rvert$ depends only on the splitting type of the primes in $N/L$ and $L/K$, this can be determined using only $H$ and the Artin map.
  If this gcd divides $m$,
  determine a defining equation for $N$ and test whether $S_N$ satisfies (S1)--(S4). If so, return $N$.
  Otherwise continue with the remaining subgroups. If no subgroup yields such an extension, go to Step~(1) and choose a different modulus $\mathfrak{m}$.
\end{enumerate}
By enumerating all $G$-invariant moduli $\mathfrak{m}$, the procedure stops if and only if there exists an abelian extension $N/L$ of degree $m$,
Galois over $K$, satisfying \eqref{better N} and such that $S_N$ satisfies (S1)--(S4).
Remark~\ref{rem:no-optimal-auxiliary-field} shows that the procedure need not terminate.
Remark~\ref{rem:Nisbetter} describes the values obtained for a sample of fields using a finite stopping criterion.

\subsection{Reduction to Galois $p$-extensions}
Recall that $L/K$ is normal of degree $n$ with Galois group $G$.
For each prime $p$, denote by $G_p$ a $p$-Sylow subgroup of $G$,
so that $L$ is a Galois $p$-extension over the fixed field $L^{G_p}$.
For each $p$, the inclusion $G_p \to G$ induces a restriction map $\operatorname{res}^G_{G_p} \colon
\coho^2(G, C_L) \to \coho^2(G_p, C_L)$. 
The following classical cohomological argument shows that the restrictions determine the fundamental class uniquely.

\begin{lemma}\label{lem:pred}\hfill
\begin{enumerate}
\item
    The natural map
    \[\coho^2(G, C_L) \longrightarrow \prod_{p \mid n} \coho^2(G_p, C_L),\
      \alpha \longmapsto (\operatorname{res}^G_{G_p}(\alpha))_{p} \]
    is an isomorphism.
    \item 
      For $\alpha \in \coho^2(G, C_L)$ we have $\alpha = \alpha_{L/K}$ if and only if
      $\operatorname{res}^{G}_{G_p}(\alpha) = \alpha_{L/L^{G_p}}$ for all prime divisors $p$ of $n$.
\end{enumerate}
\end{lemma}

\begin{proof}
  (1) The homomorphism $f$ is injective by \cite[Corollary 9.90]{MR2455920}.
  Since the domain and the codomain have cardinality $\lvert G \rvert$, the map is a bijection.

    (2) This follows from (1) since restriction maps fundamental classes to fundamental classes (see \cite[11.2]{MR220697}).
\end{proof}

If a set of places of $L$ satisfies properties S(1)--S(4) with respect to the extension $L/K$,
then it clearly satisfies these properties with respect to any subextension, in particular to $L/L^{G_p}$. 
Thus for each prime divisor $p$ we also have canonical isomorphisms
$\coho^2(G_p, C_L) \cong \coho^2(G_p, C_{L, S}^f)$ which commute with the restriction maps $\operatorname{res}^G_{G_p}$.

\begin{algorithm}\label{alg:red}
  Given a normal extension of number fields $L/K$ with Galois group $G$ and a finite set of places $S$ of $L$
  satisfying (S1)--(S4), the following steps determine $\smash{\alpha_{L/K} \in \coho^2(G, \CLSf)}$:   
\begin{enumerate}
    \item 
    Compute $\coho^2(G, \CLSf)$ and $\coho^2(G_p, \CLSf)$ for each prime divisor $p$ of $\lvert G \rvert$.
    \item
    For each prime divisor $p$ determine the global fundamental class $\alpha_{L/L^{G_p}} \in \coho^2(G_p, C_{L, S}^f)$ using Algorithm~\ref{alg:main}.
    \item
    Determine the map
    \[
      \coho^2(G, \CLSf) \longrightarrow \prod_{p \mid n} \coho^2(G_p, \CLSf),\qquad
      \alpha \longmapsto (\operatorname{res}^G_{G_p}(\alpha))_{p},
    \]
    of finite abelian groups, and compute $\alpha_{L/K}$ as the preimage of $(\alpha_{L/L^{G_p}})_p$.
\end{enumerate}
\end{algorithm}

\begin{remark}
  There are two advantages of the prime-by-prime approach of Algorithm~\ref{alg:red}
  over the direct approach of Algorithm~\ref{alg:main} for $L/K$.
  Recall that Algorithm~\ref{alg:main} requires
  the construction of an auxiliary Galois extension $N/L$ satisfying Condition~\eqref{conditionN}.
  In the prime-by-prime approach, for each $p$ dividing $|G|$, we only need
  an auxiliary Galois extension $N_p/L^{G_p}$ containing $L$ and satisfying Condition~\eqref{conditionN}.
  Thus the advantages are firstly that in many cases $[N_p:L]$ will be smaller than $[N:L]$ and secondly
  that the $N_p$ need only be Galois over $L^{G_p}$.
\end{remark}

The following result is of interest if we use the first approach in Step (2) of Algorithm \ref{alg:main} for
the computation of $\alpha_{N/K}^{m}$ or the $\alpha_{N_p/L^{G_p}}^{m_p}$, respectively,
where $m=[N:L]$ and $m_p=[N_p:L]$.
We set
 $d = \gcd([G : G_v] : v \in S(G))$ and $d_p = \gcd([G_p : (G_p)_v] : v \in S(G_p))$.

\begin{lemma}
    We have 
    \[
    d = \prod_{p \, \mid \, |G|} d_p.
    \]
\end{lemma}

\begin{proof}
Let $p$ be a prime divisor of $\lvert G \rvert$.
We set $G_{p, v} := (G_p)_v$.
By definition we have
\[ \ord_p(d) = \min(\ord_p(\lvert G \rvert) - \ord_p(\lvert G_v\rvert) : v \in S(G)) = \ord_p(\lvert G\rvert) - \max(\ord_p(\lvert G_v\rvert) : v \in S(G)) \]
and similarly $d_p = p^{\ord_p(d_p)}$, where
\[
  \ord_p(d_p) = \ord_p(\lvert G_p \rvert) - \max(\ord_p(\lvert G_{p, v} \vert) : v \in S(G_p)).
\]
So it suffices to show that
    \[
    \max(\ord_p(|G_v|) \colon v \in S(G)) = \max(\ord_p(|G_{p,s}|) \colon s \in S(G_p)).
    \]
    Let $v \in S(G_p)$. Then $G_{p,v} = G_p \cap G_v \le G_v$ and hence 
    \[
    \ord_p(\lvert G_{p, v}\rvert) \leq \ord_p(\lvert G_v\rvert) = \ord_p(|G_{\sigma(v)}|) \text{ for all } \sigma \in G,
    \]
    and so
    \[
    \max(\ord_p(|G_v|) \colon v \in S(G)) \geq \max(\ord_p(|G_{p,v}|) \colon v \in S(G_p)).
    \]
    Conversely, fix $v \in S(G)$ and let $H$ be a $p$-Sylow subgroup of $G_v$. Then there exists a $\sigma \in G$ such that $H \le \sigma^{-1} G_p\sigma$. It follows that 
    $G_p \cap \sigma G_v\sigma^{-1} = \sigma H \sigma^{-1}$.
    Let $w \in S(G_p)$ such that $\sigma(v)$ is in the $G_p$-orbit of $w$. Since $G_p \cap \sigma G_v\sigma^{-1} = G_{p, \sigma(v)}$ we obtain
    \[
    \ord_p(\lvert G_{p,w} \vert) = \ord_p(\lvert G_{p,\sigma(v)} \rvert) = \ord_p(\lvert H \rvert) = \ord_p(\lvert G_v \rvert)
    \]
    and hence 
    \[
    \max(\ord_p(\lvert G_v \rvert) \colon v \in S(G)) \leq \max(\ord_p(\lvert G_{p,v} \rvert) \colon s \in S(G_p)). \qedhere
    \]
\end{proof}

\section{Computing Galois groups via the Shafarevich--Weil theorem}\label{sec:shafa}

\subsection{Constructive variant of Shafarevich--Weil}

In this section, we show how the explicit computations with Galois cohomology can be used to determine
Galois groups of towers of number fields. To establish this connection, we will use the notion of group extensions.
Let $A$ be a finite abelian group and let $G$ be a finite group. An extension of $G$ by $A$ is a group $\Gamma$ together
with an exact sequence
\[
  1 \longrightarrow A \longrightarrow \Gamma \longrightarrow G \longrightarrow 1.
\]
For such an extension, $A$ is naturally a $G$-module and the equivalence classes of extensions of $G$ by $A$ inducing this action are in
bijection with $\coho^2(G, A)$; see~\cite[9.1.2]{MR2455920}.
Note that given a 2-cocycle represented by $c \colon G \times G \to A$, the group $\Gamma$ can be determined explicitly.

Group extensions naturally arise when investigating Galois groups of towers of number fields.
Throughout this section, we will consider the following situation.
Let $L/K$ be a Galois extension with Galois group $G$ and $E/L$ an abelian extension such that $E/K$ is Galois. Then the canonical sequence of Galois groups
\[
  1 \lra \Gal(E/L) \lra \Gal(E/K) \lra G \lra 1
\]
is exact.
The celebrated theorem of Shafarevich--Weil determines the equivalence class of this extension
(see~\cite[Chapter XV, Theorem 6]{MR2467155} or~\cite{MR1846453}) in terms of the reciprocity homomorphism
$\theta \colon C_L \to \Gal(E/L)$ of class field theory.

\begin{theorem}[Shafarevich--Weil]\label{thm:shafa}
Let $\theta^* \colon \coho^2(G, C_L) \to \coho^2(G, \Gal(E/L))$ be the canonical map induced by $\theta$. Then the extension class of
\[ 1 \lra \Gal(E/L) \lra \Gal(E/K) \lra G \lra 1 \]
is equal to $\theta^*(\alpha_{L/K})$, the image of the global fundamental class.
\end{theorem}

To apply this theorem in our setting, we have to ensure that the reciprocity homomorphism is
compatible with the approximation $C_{L,S}^f$ of $C_L$. Recall the definition of $I_{L,S}^q$ and $C_{L,S}^q$
in Remark \ref{q-f diagram}.

\begin{lemma}\label{lem:artinhelper2}
  Assume that $S$ is a set of places of $L$ satisfying conditions (S1)--(S4), containing the ramified places of $E/L$,
  and that for each finite place $v \in S$ and extension $w$ to $E$, we have $X_v \subseteq N_{E_w/L_v}(E_w^\times)$.
  Then the map
  \[
    \theta^q \colon C_{L, S}^q \lra \Gal(E/L), \ \overline{(\overline{\alpha_v})_{v \in S}} \longmapsto
    \prod_{v \in S} \theta_v(\alpha_v),
  \]
  is a well-defined homomorphism, where $\theta_v \colon L_v^\times \to \Gal(E_w/L_v) \subseteq \Gal(E/L)$
  is the local reciprocity map. Moreover, the diagram
\[\begin{tikzcd}
	{C_L} & {C_S(L)} & {C_{L,S}} & {C_{L,S}^q} \\
	\Gal(E/L)
	\arrow[two heads, from=1-1, to=1-2]
	\arrow["\theta", from=1-1, to=2-1]
	\arrow["\cong", from=1-2, to=1-3]
	\arrow[two heads, from=1-3, to=1-4]
	\arrow["{\theta^q}", from=1-4, to=2-1]
\end{tikzcd}\]
commutes.
\end{lemma}

\begin{proof}
  Recall that $C_S(L) = I_L/L^\times U_S$. If $(\alpha_v)_v \in U_S$, then $\alpha_v \in U_{L_v}$ for $v \not\in S$.
  By \cite[4.2 Corollary]{MR220697}
  the map $\theta$ vanishes on $U_S$ and thus factors through $C_S(L)$. Composing with the canonical isomorphism $C_{L, S} \to C_S(L)$ we obtain the induced map
  \[ C_{L, S} \lra \Gal(E/L), \ (\alpha_v)_{v \in S} \longmapsto \prod_{v \in S} \theta_v(\alpha_v). \]
  Since each $\theta_v$ has kernel $N_{E_w/L_v}(E_w^\times)$, which contains $X_v$ by assumption, the map factors through $C_{L, S}^q$ and we obtain $\theta^q$ as claimed.
\end{proof}

We now give an application to the determination of Galois groups of number fields which are constructed
via constructive class field theory (see~\cite{Cohen2008,FHS2019}).
To this end, assume that the abelian extension $E/L$ is parametrized by a modulus $\mathfrak m = \frm_0\frm_\infty$ and a subgroup
$H$ of the ray class group $\mathrm{Cl}_{\mathfrak m}$ of $L$. In particular, the reciprocity homomorphism $\theta$ factors as
\[
  C_L \xrightarrow{\phantom{x}\hat\theta\phantom{x}} \mathrm{Cl}_\frm/H \longrightarrow \Gal(E/L)
\]
and induces an isomorphism $\mathrm{Cl}_\mathfrak m/H \to \Gal(E/L)$ which coincides with the classical Artin map in the
ideal theoretic formulation of global class field theory.
Since $E/K$ is normal, we may assume that $\mathrm{Cl}_\mathfrak m$ and $H$ are $G$-invariant;
in particular $\mathrm{Cl}_\mathfrak m/H \to \Gal(E/L)$ is an isomorphism of $G$-modules.
Hence, by the theorem of Shafarevich--Weil, under the induced isomorphism
$\coho^2(G, \Gal(E/L)) \to \coho^2(G, \mathrm{Cl}_\mathfrak m/H)$ the extension class $\alpha$ of
\begin{equation}\label{extension alpha}
  1 \lra \Gal(E/L) \lra \Gal(E/K) \lra G \lra 1
\end{equation}
corresponds to $\hat{\theta}^*(\alpha_{L/K}) \in \coho^2(G, \mathrm{Cl}_\mathfrak m/H)$.

{
Combining Lemma~\ref{lem:artinhelper2} with the results of the preceding sections yields an algorithm for determining this extension class.
In practical applications, one often fixes the extension $L/K$ and considers many abelian extensions $E/L$.
We therefore assume that the fundamental class $\alpha_{L/K}^f \in \coho^2(G, \CLSf)$ has already been computed for a fixed set of places $S$ and fixed choices of $X_v$ and $W_v$.
Applying Lemma~\ref{lem:artinhelper2} requires adapting both $S$ and the subgroups $X_v$ to the extension $E/L$.
The main purpose of the algorithm is thus to adapt the precomputed fundamental class to these new choices without recomputing the relevant cohomology groups from scratch.

\begin{algorithm}\label{algo sha}
  Assume that we have chosen a set $S$ to satisfy (S1)--(S4) and have already determined
  the image  $\smash{\alpha^f_{L/K}} \in \smash{\coho^2(G, C^f_{L, S})}$ of the global fundamental class $\alpha_{L/K}$
  by one of the algorithms in Section~\ref{computation of gfc}.
  We compute the extension class $\alpha \in \coho^2(G, \mathrm{Cl}_\mathfrak m/H) \simeq \coho^2(G, \Gal(E/L))$ of \eqref{extension alpha}.
    \begin{enumerate}
    \item 
      Enlarge $S$ to contain the places in the support of $\mathfrak m$ (these contain the ramified places of $E/L$) and denote the new set
      by $T$. Then use Subsection~\ref{increasing S} to determine a morphism $\iota_{S, T}^f \colon \CLSf \to \CLTf$ which induces the canonical isomorphism $\coho^2(G, \CLSf) \to \coho^2(G, \CLTf)$. Since the induced map is given by post-composition with $\iota_{S, T}^f$ we can determine a 2-cocycle in $\cohoZ^2(G, \CLTf)$ representing the fundamental class. Note that for this step we do not have to compute $\coho^2(G, \CLTf)$.
    \item 
    Now for all finite places $v$ in $T$ dividing $\mathfrak{m}_0$ we
    choose $\tilde X_v$ (see Remark~\ref{rem:chooseX}) such that
    $\tilde X_v \subseteq 1 + \mathfrak{p}_v^l$, where $l = \ord_v(\mathfrak m_0)$
    and such that $\tilde X_v \subseteq X_v$ for all $v\in T$.
    Let $\tilde C^f_{L, T}$ denote the id\`ele class group constructed with respect to $\tilde X_v$ for all finite places $v$ in $T$.
    As described in Remark~\ref{do not redo}~(2) we can determine
    preimages under the canonical map
    $\coho^2(G, \tilde C^f_{L, T}) \to \coho^2(G, \CLTf)$.
    Thus we can determine a 2-cocycle
    $c_{L/K}^f \in \cohoZ^2(G, \tilde C_{L, T}^f)$ representing the fundamental class,
    again without computing $\coho^2(G, \tilde C^f_{L, T})$.
    \item
    Now let $w$ be a place of $E$ above $v$.
    Since the conductor of $E/L$ divides $\mathfrak m$, it follows from the properties of the
    conductor of the local extension $E_w/L_v$ that $1 + \mathfrak p_v^l \subseteq N_{E_w/L_v}(E_w^\times)$.
    Thus the enlarged set $T$ and the adapted sets $\tilde X_v$ satisfy the assumption of Lemma~\ref{lem:artinhelper2}
    (which also applies to $\hat\theta$ instead of $\theta$) and we obtain the following commutative diagram:
\[\begin{tikzcd}
	{\coho^2(G, C_L)} & {\coho^2(G, \tilde C_{L,T}^q)} & {\coho^2(G, \tilde C_{L,T}^f)} \\
  {\coho^2(G, {\operatorname{Cl}_{\mathfrak m}}/H)}
	\arrow["\cong", from=1-1, to=1-2]
	\arrow["{\hat\theta^*}"', from=1-1, to=2-1]
	\arrow["{\hat\theta^{q*}}"', from=1-2, to=2-1]
	\arrow["{\iota^*}"', from=1-3, to=1-2]
	\arrow["{(\hat\theta^q \circ \iota)^*}", from=1-3, to=2-1]
\end{tikzcd}\] 
where $\iota \colon \tilde C_{L, T}^f \to \tilde C_{L, T}^q$ is the inclusion of Remark~\ref{q-f diagram}.
By the theorem of Shafarevich--Weil, we have
\[ \alpha = \hat\theta^*(\alpha_{L/K}) = \hat\theta^{q\ast}(\iota^\ast([c_{L/K}^f])) = (\hat\theta^q \circ \iota)^\ast([c_{L/K}^f]). \] 
The element
$(\hat\theta^q \circ \iota)^{*}([\smash{c_{L/K}^f}])$ is represented by the 2-cochain $\smash{\hat\theta^q \circ \iota \circ c^f_{L/K}}$.
By Lemma~\ref{lem:artinhelper2}, the map $\smash{\hat\theta^q}$ is a product of local reciprocity maps,
which can be evaluated using the method of Kl\"uners--Acciaro~\cite[Section 3]{AccKlue2000}. 
\end{enumerate}
\end{algorithm}
}

\begin{remark}
  Let $L/K$ be a Galois extension with Galois group $G$ and let $E/L$ be an abelian extension.
  Although $E/K$ is in general not normal, the preceding discussion can be used to determine the Galois group of the normal closure $\tilde{E}/K$.
  When $E/L$ is parametrized by the subgroup $H$ of a ray class group $\mathrm{Cl}_{\mathfrak{m}}$ of $L$, the parametrization of the extension $\tilde{E}/L$ can be found as follows.
  Assume that $\mathfrak m$ is invariant under the natural action of $G$.
  Then $\tilde{E}/L$ is abelian and corresponds to the subgroup $\cap_{\sigma \in G}\sigma(H)$ of $\mathrm{Cl}_{\mathfrak{m}}$; and hence can be determined easily from the input.
\end{remark}

\subsection{Weak version of Shafarevich--Weil}
Using Algorithm \ref{algo sha} we can compute the extension class $\alpha \in \coho^2(G, \Gal(E/L))$ of the group extension
\[
  1 \lra \Gal(E/L) \lra \Gal(E/K) \lra \Gal(L/K) \lra 1.
\]
We now describe a weaker version  of the Shafarevich--Weil theorem which only determines the isomorphism class of $\Gal(E/K)$. This
only requires the computation of an arbitrary generator of $\coho^2(G, \CLSf)$ and, in particular, avoids any computations in field extensions
$N/L$ as in Subsection \ref{constructing the gfc}.

The result depends on the following observations about group extensions.
Let $G$ be a finite group and $A$ a $G$-module.
Recall (see, for example,~\cite[Section 9.5.1]{MR2455920}) that a compatible pair $(\sigma, f)$ from $(G, A)$ to $(G, A)$ consists of homomorphisms $\sigma \colon G \to G$, $f \colon A \to A$, such that $f(\sigma(g)\cdot a) = g \cdot f(a)$ for all $g \in G$, $a \in A$.
A compatible pair $(\sigma, f)$ acts on a $2$-cochain $G \times G \to A$ by postcomposing with $f$ and precomposing with $\sigma \times \sigma$.
This induces an action on $\coho^2(G, A)$, which we denote by $(\sigma, f) \cdot u$ for $u \in \coho^2(G, A)$.

\begin{lemma}\label{lem:coho1}
Let $A$ be a $G$-module, and let
\begin{eqnarray*}
&& 1 \lra A \stackrel{\iota_1}\lra \Gamma_1 \stackrel{\pi_1}\lra G \lra 1, \\
&& 1 \lra A \stackrel{\iota_2}\lra \Gamma_2 \stackrel{\pi_2}\lra G \lra 1
\end{eqnarray*}
be extensions with classes $u, v \in \coho^2(G, A)$, respectively. Then the following are equivalent:
\begin{enumerate}
    \item
There exists an isomorphism $\psi \colon \Gamma_1 \rightarrow \Gamma_2$ such that the restriction $\psi|_A \colon A \rightarrow A$ is a
$G$-homomorphism.
    \item
    There exists a compatible pair $(\sigma, f)$ consisting of isomorphisms $\sigma$ and $f$ such that $(\sigma, f) \cdot u = v$. 
\end{enumerate}
\end{lemma}

\begin{proof}
  See~\cite[Section 2.7.4]{HEO2005}.
\end{proof}

\begin{lemma}\label{lem:coho2}
  Let $A$ be a finite $G$-module and let
  \begin{eqnarray*}
    && 1 \lra A \lra \Gamma_1 \lra G \lra 1 \\
    && 1 \lra A \lra \Gamma_2 \lra G \lra 1
  \end{eqnarray*}
  be group extensions with classes $u, v \in \coho^2(G, A)$ respectively. Assume that $v = u^k$ with $\gcd(k, \ord(u)) = 1$
  (or equivalently, $\langle u \rangle =  \langle v \rangle$). Then $\Gamma_1 \cong \Gamma_2$.
\end{lemma}

\begin{proof}
  We decompose $A = A_{1} \oplus \dotsb \oplus A_{r}$, where $p_1,\dotsc,p_r$ are the distinct prime divisors of $\lvert A \rvert$ and $A_{i}$ denotes the $p_i$-Sylow subgroup of $A$ for $1 \leq i \leq r$.
  Then canonically we obtain a decomposition $\coho^2(G, A) = \coho^2(G, A_{1}) \oplus \dotsb \oplus \coho^2(G, A_{r})$, so that $u = (u_i)_{1 \leq i \leq r}$ and $v = (v_i)_{1 \leq i \leq r}$. For $1 \leq i \leq r$  we define \[
    l_i = \begin{cases} k, & \text{ if } p_i \nmid k, \\ 1, & \text{ if } p_i \mid k, \end{cases}
  \]
  and $f_i  \colon A_{i} \to A_{i}, \, a_i \mapsto a_i^{l_i}$.
  Since each $f_i$ is an isomorphism of $A_i$, the induced map $f = (f_1,\dotsc,f_r)$ is an isomorphism of $A$.

  For every $1 \leq i \leq r$, the map $f_i$, which is just the $l_i$-power map, is a $G$-homomorphism. Hence the same is true for $f$, so that $(\id_G, f)$ is a compatible pair from $(G, A)$ to $(G, A)$.
  We claim that $(\id_G, f) \cdot u = v$, which is equivalent to $(\id_G, f_i) \cdot u_i = v_i$ for all $1 \leq i \leq r$.
  First note that as $f_i$ is just the $l_i$-power map, we have $(\id_G, f_i) \cdot u = u^{l_i}$.
  Now if $p_i \nmid k$, then
  \[
    (\id_G, f_i) \cdot u_i = u_i^{l_i} = u_i^{k} = v_i.
  \] 
  If $p_i \mid k$, then $\gcd(k, \ord(u)) = 1$ implies that $p_i \nmid \ord(u)$. Since $\ord(u_i)$ is a $p_i$-power and divides $\ord(u)$, we have $u_i = 1$.
  Since $\ord(v) = \ord(u)$ the same holds for $v_i$ and we obtain
  \[ (\id_G, f_i) \cdot u_i = u_i^{l_i} = u_i = 1 = v_i. \]
  The claim now follows from Lemma~\ref{lem:coho1}.
\end{proof}

Applied in the context of the theorem of Shafarevich--Weil we obtain the following weaker version.

\begin{coro}\label{coro:shafaweak}
  Let $L/K$ be a Galois extension with Galois group $G$ and let $E/L$ be an abelian extension such that $E/K$ is Galois.
  Let $\alpha$ be a generator of $\coho^2(G, C_L)$ and let
\[ 1 \lra \Gal(E/L) \lra \Gamma \lra G \lra 1 \]
be an extension corresponding to $\theta^*(\alpha) \in \coho^2(G, \Gal(E/L))$. Then $\Gal(E/K) \cong \Gamma$.
\end{coro}

\begin{proof}
    Since $\langle \alpha \rangle = \langle\alpha_{L/K}\rangle$, we also have $\langle \theta^*(\alpha)\rangle = \langle \theta^\ast(\alpha_{L/K})\rangle$. Thus the claim follows from Lemma~\ref{lem:coho2} and the theorem of Shafarevich--Weil.
\end{proof}

\begin{remark}\label{rem:weak-shafa-algo}
  As with Theorem~\ref{thm:shafa}, Corollary~\ref{coro:shafaweak} can be made algorithmic. The only difference is that we just need a generator of $\smash{\coho^2(G, C_{L, S}^f)}$ instead of the fundamental class, which is in general much easier to compute (see Remark~\ref{rem:onlygenerator}).
\end{remark}

\subsection{Local variations}

The theorem of Shafarevich--Weil is valid in the abstract setting of class formations; in particular it holds for local fields. (In fact, it was first proved for local fields by Shafarevich in~\cite{MR18170}). In this case it has the following form.
Let $L/K$ be a Galois extension of $p$-adic fields with Galois group $G$, and let $E/L$ be an abelian extension such that $E/K$ is Galois. Denote by $\theta \colon L^\times \to \Gal(E/L)$ the local reciprocity homomorphism.

\begin{theorem}[Shafarevich]\label{thm:shafalocal}
Let $\theta^* \colon \coho^2(G, L^\times) \to \coho^2(G, \Gal(E/L))$ be the canonical map induced by $\theta$. Then the extension class of
\[ 1 \lra \Gal(E/L) \lra \Gal(E/K) \lra \Gal(L/K) \lra 1 \]
is equal to $\theta^*(\alpha_{L/K})$, where here $\alpha_{L/K} \in \coho^2(G, L^\times)$ denotes the local fundamental class.
\end{theorem}

\begin{remark}
  Without going into details, we mention the following algorithmic applications, which are similar to the global case.
  \begin{enumerate}
    \item
      The abelian extension $E/L$ is uniquely determined by the norm group $N_{E/L}(E^\times)$ and the reciprocity homomorphism induces an isomorphism $L^\times/N_{E/L}(E^\times) \to \Gal(E/L)$. 
      If $E/L$ is given implicitly by the quotient group $L^\times/N_{E/L}(E^\times)$, the extension class can be determined as follows.
Section~\ref{sec:local} describes the computation of the image of the local fundamental class
      in $\coho^2(G, L^\times/X)$.
      By Remark~\ref{rem:chooseX} the subgroup $X$ can be chosen to satisfy $X \subseteq N_{E/L}(E^\times)$; in particular the local reciprocity map factors through $L^\times/X$.
      The computation of the reciprocity map itself can be done again using~\cite[Section 3]{AccKlue2000}.
    \item
      As in Corollary~\ref{coro:shafaweak}, the isomorphism class of $\Gal(E/K)$ can be determined using only (the image of) a generator of $\coho^2(G, L^\times)$, which is much easier to compute than the fundamental class.
    \item
      In \cite{GrevePhd}, the theorem of Shafarevich is used to algorithmically determine Galois groups of Eisenstein polynomials over $p$-adic fields.
      Note that in \cite{GrevePhd}, this is done by computing the fundamental class. As explained in (2), the same can be accomplished by a much simpler computation.
  \end{enumerate}
\end{remark}

\section{Example}\label{sec:example}

In this section, we illustrate the computation of the global fundamental class using our new algorithm and its application to determining Galois groups via the Shafarevich--Weil theorem.
The algorithms have been implemented in the computer algebra system \textsc{OSCAR}~\cite{OSCAR,OSCAR-Book,MR3703682}.
To the best of our knowledge, this is the first implementation for finite normal extensions $L/\QQ$ with no restrictions on the Galois group or signature.
The computations below were performed using \textsc{OSCAR} version 1.9.0 on a machine with an Apple M3 processor and 24~GB of memory.
A notebook containing the code for all examples is available at
\begin{center}
  \url{https://github.com/thofma/global-fundamental-class}
\end{center}

{
\subsection{The fundamental class}
Let $K = \QQ$ and let $L$ be the splitting field of
\[
  f = x^4 + x^3 + 7x^2 - 9x + 24 \in K[x].
\]
The polynomial $f$ defines a non-normal quartic field. Its splitting field $L$ is totally complex of degree $12$ over $K$ and can be generated by a root of
\[
  x^{12} + 53x^{10} + 1179x^8 + 14951x^6 + 29848x^4 + 397488x^2 + 4769856.
\]
We put $G = \Gal(L/K) \simeq A_4$.

Let $S$ consist of all archimedean places of $L$ and all finite places lying above $3$, $7$, and $13$, the only rational primes ramified in $L/K$.
The non-trivial proper intermediate fields comprise three fields of degree $6$, four of degree $4$, and one cubic field.
Computing their class groups and that of $L$ shows that the classes of the prime ideals lying below the finite places in $S$ generate the class group of every intermediate field.
Thus $\cl_S(F) = 0$ for every $K \subseteq F \subseteq L$, and $S$ satisfies (S1)--(S4).
All finite places in $S$ have inertia degree $1$. Their ramification indices are $2$ above $3$ and $3$ above $7$ and $13$.
Consequently, $S$ contains $6+4+4=14$ finite places and six archimedean places.
The $S$-unit rank is $6+14-1=19$, and the only roots of unity in $L$ are $\pm1$. Hence
\[
  \ULS = \calO_{L,S}^\times \simeq \Ze/2\Ze \oplus \Ze^{19}.
\]

We construct the finitely generated approximations $\ILSf$ and $\CLSf$ as in Section~\ref{sec:fingen}.
For a finite place $v \in S$ above a rational prime $p$, the extension $L_v/\QQ_p$ is tamely ramified, so we choose $X_v = U_{L_v}^1$.
Since the residue field is $\mathbb F_p$, we have
\[
  L_v^f = L_v^\times/X_v \simeq \Ze \oplus \Ze/(p-1)\Ze
\]
as abelian groups. Each such local quotient has two generators, so the induced modules $\ind_{G_v}^G L_v^f$ for representatives $v \in S(G)$ above $3$, $7$, and $13$ have $12$, $8$, and $8$ generators, respectively.
For the archimedean representative $v \in S(G)$, the construction of $W_v$ in Subsection~\ref{subsec:localcohom2} adds two generators to the $20$ generators of $\ULS$.
Since $[G:G_v]=6$, the induced module $\ind_{G_v}^G W_v$ contributes $6(20+2)=132$ generators.
Altogether, we obtain a presentation of $\ILSf$ with $12+8+8+132=160$ generators.
After quotienting by $\ULS$, the resulting presentation of $\CLSf = \ILSf/\ULS$ has $140$ generators.
The underlying abelian group of the approximation is
\[
  \CLSf \simeq (\Ze/2\Ze)^{11} \oplus (\Ze/6\Ze)^4 \oplus (\Ze/12\Ze)^4 \oplus \Ze^{121}.
\]

Applying Holt's algorithm, we compute a realization of $\coho^2(G,\CLSf) \simeq \Ze/12\Ze$.
The required linear algebra involves a matrix of size $(3\cdot140)\times(6\cdot140)=420\times840$, and the computation takes $22$ seconds.
The computation also yields an explicit $2$-cocycle $c_0 \in \cohoZ^2(G, \CLSf)$ whose class generates $\coho^2(G, \CLSf)$.
We next determine the global fundamental class in terms of this generator.

For $v \in S$, the local decomposition groups $G_v$ have orders $2$ or $3$, so
\[
  d = d_S = \gcd([G:G_v] \mid v \in S) = \gcd(6,4) = 2.
\]
Thus Algorithm~\ref{rem:alphad} computes $\alpha_{L/K}^2$.
To determine $\alpha_{L/K}$ itself, we construct an auxiliary extension $N/L$ of degree $d=2$ such that $N/K$ is normal, following Subsection~\ref{existence of N}.
We allow ramification at the finite places in $S$ and at the places of $L$ above prime divisors of $[L:K]$.
In less than one second, we find a suitable extension $N/L$ unramified outside the places above $2$ and $13$.
We put $\Gamma = \Gal(N/K)$, so $[N:K]=24$.

Let $T$ consist of all archimedean places of $N$ and all finite places above $2$, $3$, $7$, and $13$.
This set satisfies (S1)--(S4) for $N/K$ and contains the set $S_N$ of places of $N$ above $S$, as required in Subsection~\ref{f-inflation}.
Constructing the approximation $\CNTf$ takes $160$ seconds and yields a presentation with $490$ generators.
Applying the shrinking method of Subsection~\ref{subsec:shrinking} takes $6$ seconds and yields a $\Gamma$-module with $82$ generators and an isomorphic second cohomology group.

Computing the image of $[c_0]$ under the inflation map
\[
  \inf_G^\Gamma \colon \coho^2(G,\CLSf) \longrightarrow \coho^2(\Gamma,\CNTf)
\]
takes about $30$ seconds.
The two required local fundamental class computations, in completions of $L$ and $N$, each take less than one second using the methods of Section~\ref{sec:local}.
The inflation map is injective and satisfies
\[
  \inf_G^\Gamma(\alpha_{L/K}) = \alpha_{N/K}^{[N:L]} = \alpha_{N/K}^2,
\]
so we recover $\alpha_{L/K}$ as the unique preimage of $\alpha_{N/K}^2$.
We represent this class by a $2$-cocycle $c \in \cohoZ^2(G,\CLSf)$.
Expressing $[c]$ in terms of the generator $[c_0]$ gives
\[
  \alpha_{L/K} = [c] = [c_0]^7.
\]

\subsection{The Shafarevich--Weil theorem}
To illustrate the application of Algorithm~\ref{algo sha} to Galois group computations, we consider the biquadratic field
$L = \QQ(\sqrt{8}, \sqrt{3})$ and abelian extensions $E/L$ such that $E/\QQ$ is Galois. We put $G = \Gal(L/\QQ)$.
Since we only seek the isomorphism class of $\Gal(E/\QQ)$, we use the variant described in Remark~\ref{rem:weak-shafa-algo},
which requires only a generator of $\coho^2(G, C_L)$.

For a suitable set of places $S$, we first compute a generator of $\coho^2(G, \CLSf)$.
For each integer $1 \leq m \leq 100$, we use constructive class field theory to
determine all totally real quadratic extensions $E/L$ that are normal over $\QQ$ and whose conductor has
finite part equal to $m \mathcal{O}_L$.
This yields 38 extensions. For each extension, determining the isomorphism class of $\Gal(E/\QQ)$ by this method
takes 0.7 seconds on average, excluding the initial computation of $\coho^2(G, \CLSf)$.
For comparison, the direct approach using Kummer theory described in~\cite[Section~4.5]{FHS2019}
takes 0.015 seconds on average for these quadratic extensions.

As the exponent of $\Gal(E/L)$ increases, the Kummer-theoretic approach quickly becomes impractical,
whereas the time required to compute the cocycle using the Shafarevich--Weil theorem remains close to that for quadratic extensions.
For example, let $E/L$ be the ray class field for the modulus $102 \mathcal{O}_L$. Then
\[
  \Gal(E/L) \cong C_{424},
\]
and we determine $\Gal(E/\QQ)$, a group of order $1696$, as a permutation group in 10.6 seconds.
Of this time, only 0.7 seconds are needed to compute a $2$-cocycle that determines the group up to isomorphism.
Most of the remaining time is spent constructing an explicit permutation representation.
For this example, the Kummer-theoretic approach does not complete the computation within a reasonable time.
}

\appendix

\section{Explicit computation of $F$}\label{f-induction}
In this appendix we give further details of the computation of the unique inflation map $\bar F^* \colon \coho^2(G, \CLSf) \to 
\coho^2(\Gamma, \CNTf)$ of \eqref{F star bar} making diagram \eqref{inflation eq 0} commutative. This complements the constructions of
Subsection \ref{f-inflation} where we have used Galois-equivariant maps $W_v \to W_w$ and $L_v^\times/X_v \to N_w^\times / X_w$, see 
Subsection \ref{Computing f} and \eqref{inflation eq 2}, and only very briefly indicated the construction of
a map $F \colon \ILSf \to \INTf$ which induces the canonical left vertical map in
\begin{equation}\label{induction eq 0}
  \xymatrix{
    \coho^2(G, \ILSf) \ar[rr]^\simeq \ar@{.>}[d] && \coho^2(G, \ILS) \ar[d]^{\inf_G^\Gamma} \\
    \coho^2(\Gamma, \INTf) \ar[rr]^\simeq && \coho^2(\Gamma, \INT)
  }
\end{equation}
where the horizontal isomorphisms are induced by the middle vertical maps in the diagram of Remark \ref{q-f diagram}. 
To that end it is instructive to first recall the construction of the right vertical map $\inf_G^\Gamma$. For
each place $u$ of $K$ the group of $u$-id\`{e}les
\[
  \prod_{v' \mid u} L_{v'}^\times
\]
is in a natural way a $G$-module. Explicitly, for $g \in G$, we have a canonical map
\[
  L_{v'} \lra L_{g v'}, \quad \alpha_{v'} = v'\text{-}\lim_{n \ra \infty} a_n \mapsto g\alpha_{v'} := g v'\text{-}\lim_{n \ra \infty} g(a_n).
\]
Then, for $\alpha = \left( \alpha_{v'} \right)_{v' \mid u}$, the component of $g\alpha$ at $g v'$ is given by $g\alpha_{v'}$
(see also \cite[VI, \S 2]{Neu99}). In the same way, $\prod_{w' \mid u} N_{w'}^\times$ is a $\Gamma$-module and the canonical map 
\[
  \prod_{v' \mid u} L_{v'}^\times \lra \prod_{w' \mid u} N_{w'}^\times = \prod_{v' \mid u} \prod_{w' \mid v'} N_{w'}^\times
\]
is compatible with $\Gamma \to G$ in the sense of \cite[VII, \S 5]{Ser79} and thus defines the right vertical inflation map in \eqref{induction eq 0}.
To end our recap we note that there is a $G$-equivariant isomorphism
\begin{equation}\label{induction eq 1}
  \ind_{G_v}^G L_v^\times = \ZG \tensor_{\ZGv} L_v^\times \lra \prod_{v' \mid u} L_{v'}^\times, \quad g \tensor x \longmapsto \alpha,
\end{equation}
where $\alpha_{gv} = gx$ and $\alpha_{v'} = 1$ for $v' \ne gv$. Then the diagram
\begin{equation}\label{induction eq 2}
  \xymatrix{
     \ZG \tensor_{\ZGv} L_v^\times \ar[rr]^\simeq \ar[d] &&  \prod_{v' \mid u} L_{v'}^\times \ar[d]^{} \\
    \ZZ[\Gamma] \tensor_{\ZZ[\Gamma_w]} N_w^\times \ar[rr]^\simeq && \prod_{w' \mid u} N_{w'}^\times
  }
\end{equation}
commutes. Here the bottom horizontal map is the analogue of \eqref{induction eq 1} and the left vertical map is defined by
\begin{equation}\label{induction eq 3}
g \tensor x \longmapsto
\sum_{\substack{\gamma\in \Gamma/\Gamma_w\\ \bar\gamma \ \equiv\ g \bmod G_v}}
  \gamma \tensor ((\bar\gamma^{-1}g)x).
\end{equation}

Since the right vertical map in \eqref{induction eq 2} is compatible with $\Gamma \to G$ the same is true for the left vertical map.

We now turn to the definition of $F \colon \ILSf \to \INTf$ with the aim to be as explicit as possible in order to make the computation of $F$ amenable to immediate implementation. We essentially adapt the construction of \cite[\S 10A]{CRI} to our special situation.

We fix an infinite place $u$ of $K$ and let $v=v_1, v_2, \ldots, v_r$ denote the places of $L$ above $u$ with $r = \left| G/G_v \right|$.
For each place $v_i$ we fix a place $w_i$ of $N$ above $v_i$ and $\tau_i \in \Gamma$ with $\tau_i w = w_i$. Then, for each $i \in \{1, \ldots, r\}$
we fix a set $\{\sigma_{ij} \mid j = 1, \ldots, s\} \sseq H$ of representatives of $H/H_{w_i}$ where $s = \left| H/H_w \right|$. Then the set
\[
  \left\{ \sigma_{ij}\tau_i w \mid 1 \le i \le r, 1 \le j \le s \right\}
\]
is the set of places $w'$ of $N$ lying over $u$ and $\{ \sigma_{ij}\tau_i\}$ is a set of representatives of $\Gamma / \Gamma_w$.
Setting $g_i := \bar\tau_i = \tau_iH \in G = \Gamma/H$ the set $\{ g_i \mid 1 \le i \le r\}$ is a set of representatives of $G / G_v$. 

The canonical map in \eqref{induction eq 3} is now explicitly given by
\[
  \sum_i g_i \tensor x_i \longmapsto \sum_i \sum_j \sigma_{ij}\tau_i \tensor x_i
\]
where $x_i \in L_v^\times, i = 1, \ldots, r$. Analogously, we define an additive map
\begin{eqnarray*}
  F \colon \ZG \tensor_\ZGv W_v &\lra& \ZGamma \tensor_\ZGammaw W_w, \\
             \sum_i g_i \tensor x_i &\longmapsto& \sum_i \sum_j \sigma_{ij}\tau_i \tensor f(x_i).           
\end{eqnarray*}
We claim that $F$ is compatible with $\Gamma \to G$ and hence defines an inflation map on cohomology.
We first note that we cannot deduce this compatibility in the same way as for the map in \eqref{induction eq 3} since
\begin{equation}
  \xymatrix{
     W_v \ar[rr] \ar[d]^f &&  L_{v}^\times \ar[d]^{} \\
    W_w \ar[rr] && N_{w}^\times
  }
\end{equation}
does not commute in general. We therefore give a direct computational proof. For fixed $i \in \{1, \ldots, r\}$, $\mu \in \Gamma$ and $x \in W_v$
we have to show
\begin{equation}\label{induction eq 4}
  \mu F(g_i \tensor x) = F(\bar\mu g_i \tensor x).
\end{equation}
For the left-hand side we have
\[
  \mu F(g_i \tensor x) = \sum_j \mu \sigma_{ij}\tau_i \tensor f(x).
\]
For the computation of the right-hand side we write
\[
  \mu \sigma_{ij}\tau_i = \sigma_{k, \pi(j)}\tau_k \lambda_{ij}
\]
with $\lambda_{ij} \in \Gamma_w$ and a permutation $\pi \in S_s$. Note that $k$ and $\bar\lambda_{ij}$ do not depend on $j$. Hence
$\bar\mu g_i = \bar\mu \bar\tau_i = \bar\tau_k \bar\lambda_i = g_k \bar\lambda_i$ with $\bar\lambda_i = \bar\lambda_{ij}$ for all $j$.
Then
\begin{eqnarray*}
  F(\bar\mu g_i \tensor x) &=& F( g_k \bar\lambda_i  \tensor x) = F( g_k \tensor \bar\lambda_i x) \\
                           &=& \sum_l \sigma_{kl}\tau_k \tensor f(\bar\lambda_i x) \\
                           &\stackrel{(*)}=& \sum_l \sigma_{kl}\tau_k \tensor \lambda_i f(x) \\
                           &\stackrel{(**)}=& \sum_l \sigma_{kl}\tau_k \lambda_{i, \pi^{-1}(l)} \tensor  f(x).
\end{eqnarray*}
Here $(*)$ holds since $f$ is $G_v$-equivariant by Remark \ref{Gv invariance} 
and $(**)$ uses the independence of $\bar\lambda_{ij}$ of $j$. Since
\[
  \sum_l \sigma_{kl}\tau_k \lambda_{i, \pi^{-1}(l)} = \sum_j \sigma_{k,\pi(j)}\tau_k \lambda_{ij} = \sum_j \mu \sigma_{ij}\tau_i
\]
equality \eqref{induction eq 4} follows.

We have now defined an inflation map
\begin{equation}\label{induction eq 5}
  \coho^2(G, \ind_{G_v}^G W_v) \lra \coho^2(\Gamma, \ind_{\Gamma_w}^\Gamma W_w)
\end{equation}
which a priori depends on the non-unique map $f \colon W_v \to W_w$ (and possibly on other choices made in the course of the construction of $F$).
The following diagram shows that the map in \eqref{induction eq 5} is actually independent of any of these choices.
Consider

\vspace{1cm}

\begin{equation}\label{induction eq 6}
  \xymatrix{
    \coho^2(G, \ind_{G_v}^G (\Ze, U_{L,S,\tor})) \ar@/^2pc/[rrrr] \ar[rr]^\simeq \ar[d] && \coho^2(G, \ind_{G_v}^G W_v) \ar[rr]^\simeq \ar[d] && \coho^2(G, \ind_{G_v}^G L_v^\times) \ar[d] \\
    \coho^2(\Gamma, \ind_{\Gamma_w}^\Gamma U_{N,T})  \ar@/_2pc/[rrrr] \ar[rr] && \coho^2(\Gamma, \ind_{\Gamma_w}^\Gamma W_w) \ar[rr]^\simeq &&
    \coho^2(\Gamma, \ind_{\Gamma_w}^\Gamma N_w^\times)
  }
\end{equation}

\vspace{1cm}

In the right rectangle the right vertical map is the canonical inflation map in \eqref{induction eq 2} and the isomorphisms are induced by
the inclusions $W_v \sseq L_v^\times$ and   $W_w \sseq N_w^\times$ respectively. In the left rectangle the left vertical map and the bottom
horizontal map are induced by the inclusions
\[
  (\Ze, U_{L,S,\tor}) \sseq \ULS \sseq \UNT \sseq W_w.
\]
The top horizontal isomorphism in the left rectangle results from \eqref{W_v def} and, finally, the middle vertical map is the inflation map
induced by $F$. Now the commutativity of
\[
  \xymatrix{
    \ULS  \ar[rr]^{\iota_v}  \ar[d] && L_v^\times \ar[d] \\
    \UNT  \ar[rr]^{\iota_w}   && N_w^\times 
  }
\]
shows that the big rectangle commutes. Furthermore, the left rectangle commutes because of \eqref{inflation eq 5}, or explicitly for $x \in \ULS$
\[
  \xymatrix{
    g_i \tensor x   \ar@{|->}[rr]  \ar[dd] && g_i \tensor \iota_v(x) \ar[d] \\
                                           && \sum_j \sigma_{ij}\tau_i \tensor f(\iota_v(x)) \ar@{=}[d] \\
    \sum_j \sigma_{ij}\tau_i \tensor x \ar[rr] && \sum_j \sigma_{ij}\tau_i \tensor \iota_w(x)
  }
\]
Hence the right rectangle is also commutative and thus the middle map in \eqref{induction eq 6} is actually independent of all choices.

\bibliographystyle{amsalpha}

\begingroup
\let\gfcTheBibliography\thebibliography
\renewcommand{\thebibliography}[1]{\gfcTheBibliography{DEF{\etalchar{+}}25}}
\bibliography{ref_faetnc}
\endgroup

\end{document}